\documentclass[11pt]{amsart}
\usepackage[colorlinks=true,citecolor=blue,linkcolor=blue, backref=page]{hyperref}
\usepackage{amssymb,verbatim,amscd,amsmath,graphicx}
\usepackage{enumerate}
\usepackage{graphicx}
\usepackage{caption}
\usepackage{subcaption}
\usepackage{pdfsync}
\usepackage{color,colortbl}
\usepackage{fullpage}
\usepackage{comment}
\usepackage{multirow}
\usepackage{enumitem}
\usepackage{cleveref}
\numberwithin{equation}{section}
\newtheorem*{introthm*}{Theorem}
\newtheorem{theorem}{Theorem}[section]
\newtheorem{lemma}[theorem]{Lemma}
\newtheorem{proposition}[theorem]{Proposition}
\newtheorem{corollary}[theorem]{Corollary}

\theoremstyle{definition}
\newtheorem{definition}[theorem]{Definition}

\newtheorem{def-prop}[theorem]{Definition-Proposition}

\newtheorem{remark}[theorem]{Remark}
\newtheorem{example}[theorem]{Example}

\newtheorem{question}[theorem]{Question}

\DeclareMathOperator{\reg}{reg}

\DeclareMathOperator{\Ass}{Ass}
\DeclareMathOperator{\Min}{Min}

\DeclareMathOperator{\ord}{ord}
\DeclareMathOperator{\wt}{wt}
\DeclareMathOperator{\dist}{dist}
\newcommand{\Soc}{\operatorname{Soc}}
\newcommand{\im}{\operatorname{im}}
\newcommand{\blk}{\mathrm{blk}}

\newcommand{\CC}{{\mathbb C}}

\newcommand{\PP}{{\mathbb P}}

\newcommand{\NN}{{\mathbb N}}
\newcommand{\QQ}{{\mathbb Q}}
\newcommand{\RR}{{\mathbb R}}

\newcommand{\kk}{{\Bbbk}}

\def\C{{\mathcal C}}

\def\Z{{\mathcal Z}}

\def\mm{{\mathfrak m}}

\def\pp{{\mathfrak p}}

\def\vv{{\rm v}}
\def\ahat{\widehat{\alpha}}

\def\1{{\bf 1}}
\def\0{{\bf 0}}

\begin{document}

\title{Asymptotic ${\rm V}$-numbers of symbolic powers of ideals of fat points and multiplicity codes}

\author{Th\'ai Th\`anh Nguy$\tilde{\text{\^E}}$n}
\address{University of Dayton, Department of Mathematics and Statistics,
	300 College Park, Dayton, OH 45469, USA \\
	and University of Education, Hue University, 34 Le Loi St., Hue, Viet Nam}
\email{tnguyen5@udayton.edu}


\begin{abstract}
    Let $I$ be a graded ideal with no embedded primes in a polynomial ring over a perfect field $\kk$. We show that the $\vv$-numbers and the initial degrees of symbolic powers of $I$ grow linearly at the same rate, that is, $\lim_{n \to \infty} \vv(I^{(n)})/n = \lim_{n \to \infty} \alpha(I^{(n)})/n$. 
    In particular, this result holds for the defining ideal of any fat point scheme in a projective space. In light of Nagata's conjecture, the function $\vv(I^{(n)})$ may not be eventually quasi-linear, even for defining ideals of points in $\PP^2$.
    Our approach also establishes sharp bounds on the $\vv$-numbers in terms of the initial degrees.
    The same limits for local $\vv$-numbers of graded ideals being intersections of symbolic powers of distinct prime ideals are shown to exist, but might not be equal to that of the $\vv$-numbers.
    For projective multiplicity codes, our results identify the asymptotic degree threshold for a word supported at one point and only in its highest-order derivative layer. 
    We also obtain limiting information rates governed by the Waldschmidt constant and block-distance bounds, recovering the rate--distance tradeoff for Cartesian grids.
\end{abstract}
\maketitle

\section{Introduction}
\label{sec.intro}

The study of the asymptotic behavior of algebraic invariants associated with ordinary and symbolic powers of ideals is a central theme in commutative algebra. 
For a graded ideal $I$ in a polynomial ring $S = \kk[x_0, \dots, x_N]$, understanding how numerical invariants, such as the \emph{initial degree} $\alpha(I)$, the \emph{Castelnuovo-Mumford regularity} $\reg(S/I)$, and socle degrees, evolve under symbolic powers $I^{(n)}$ connects deeply to the underlying geometry of the schemes they define. 
A standard measure of asymptotic growth is the \emph{Waldschmidt constant} $\ahat(I) = \lim_{n \to \infty} \frac{\alpha(I^{(n)})}{n}$, which captures the asymptotic minimal degree of a hypersurface containing the scheme defined by $I^{(n)}$. 
While $\alpha(I)$ is a classic invariant, recent literature has heavily investigated a more subtle invariant: the \emph{$\vv$-number}, denoted $\vv(I)$. 
Originally introduced in \cite{CSTPV20} to study the minimum distance of linear codes associated with projective algebraic sets, the $\vv$-number measures the minimum degree of a homogeneous element $f$ such that $(I : f)$ is an associated prime of $I$. 
The local version of this invariant, the \emph{local $\vv$-number} $\vv_{\pp}(I)$ for an associated prime $\pp \in \operatorname{Ass}(I)$ is defined as the minimum degree of $f$ such that $(I : f)=\pp$.\

Since its introduction, the investigation of the $\vv$-number has expanded rapidly. A major focus has been on the asymptotic behavior of the $\vv$-number for ordinary powers, $\vv(I^n)$. 
Ficarra and Sgroi \cite{FS23} proved that $n \mapsto \vv(I^n)$ is eventually a linear function for graded ideals in polynomial rings, a result later generalized to finitely generated $\NN$-graded algebras over Noetherian rings by Conca \cite{Con24}, and extended to graded modules by Fiorindo and Ghosh \cite{FG24}. 
The asymptotic study has also been generalized to Noetherian graded families and filtrations by Vamathi and Sarkar \cite{AS24}, and by Kumar, Nanduri, and Saha \cite{KNS25}, where they showed that the $\vv$-function and the initial degree function for such arbitrary Noetherian families grow linearly at the same rate, and that the $\vv$-function is eventually quasi-linear. 
Here, we say that a function $f:\NN \to \NN$ is eventually quasi-linear if there exist some period $s>0$ and rational numbers $a_i,b_i \in \QQ$ for $i = 0, \ldots, s - 1$, such that for $n\gg 0$, $f(n)=a_in+b_i$ whenever $n\equiv i$ (mod $s$).

This asymptotic stability even extends beyond commutative algebra, with Ficarra and Sgroi \cite{FS23} revealing connections between the asymptotic behavior of the $\vv$-function of graded filtrations and integer programming. 
On the other hand, the invariant has been studied through a combinatorial lens, leading to explicit computations and bounds, for instance, for monomial ideals \cite{SS22,Fi25} and binomial edge ideals \cite{JS24}. 

Despite this extensive structural understanding of ordinary powers and combinatorial ideals, the behavior of the $\vv$-number for \emph{symbolic powers}, $\vv(I^{(n)})$, remains elusive. 
Unlike ordinary powers, the symbolic Rees algebra $\bigoplus_{n \ge 0} I^{(n)} t^n$ is often non-Noetherian, meaning the sequence of ideals does not form a well-behaved Noetherian filtration, and traditional stabilization arguments might fail. 
\par 
\vspace{0.3em}

In this paper, we completely determine the asymptotic linear growth rate of the $\vv$-numbers for the symbolic powers of any graded ideal with no embedded primes, which is exactly that of the initial degrees. We also establish sharp bounds on $\vv$-numbers in terms of initial degrees. Our main result is the following theorem.
\par 
\vspace{0.3em}

\noindent \textbf{\Cref{thm.MainTheorem}:} Let $S$ be a polynomial ring over a perfect field $\kk$, and let $I \subset S$ be a proper graded ideal with no embedded primes. Then there exist finite constants $C, C' > 0$, independent of $n$, such that for all $n \ge 1$:
$$\alpha(I^{(n)}) - C' \le \vv(I^{(n)}) \le \alpha(I^{(n-1)}) + C.$$

Consequently, the following limit exists and the equality holds: 
$$\lim_{n \to \infty} \frac{\vv(I^{(n)})}{n} = \lim_{n \to \infty} \frac{\alpha(I^{(n)})}{n} = \ahat(I).$$

In particular, this characterizes the asymptotic growth of the $\vv$-number for the defining ideals of all \emph{fat point schemes} in $\mathbb{P}^N$. 
In light of Nagata's conjecture, this suggests that for the defining ideal $I$ of $s$ very general points, where $s\ge 10$ and $s$ is not a perfect square, the function $\vv(I^{(n)})$ cannot be eventually quasi-linear. 
In the language of \emph{separators} of fat points \cite{GMV10} or \emph{conductor degrees} of reduced points, see, for instance, \cite{Baz05}, our result says that, given a fat point scheme $\Z$ in $\PP^N$, the minimal degrees of separators across all fat points in fat point schemes $n\Z$ grow linearly at the exact same rate as that of the initial degrees of the defining ideal of $n\Z$. We note that our approach also shows that the same limit applies to the minimum socle degree of $n\Z$.

Our proofs utilize the fact that the sequence $\alpha(I^{(n)})$ is \textit{strictly} increasing. It is somewhat surprising that, although this is well known when char $\kk=0$ \cite{EM97}, to our best knowledge, the strict increase of $\alpha(I^{(n)})$ is unknown. We raise the following question which may be of independent interest: 
\par
\vspace{0.7em}
\noindent \textbf{\Cref{quest.StrictIncreaseAlpha}:} Let $I$ be a graded ideal of $S$. Is it true that $\alpha(I^{(n-1)}) < \alpha(I^{(n)})$ for all $n\ge 1$?

\par
\vspace{0.7em}
Affirmative answers are provided for any graded ideals in char $\kk=0$ in \Cref{prop.AlphaStrictIncrease} and for intersections of powers of distinct prime ideals in char $\kk>0$ in \Cref{prop.StrictIncreaseIntersectionPowerPrimes}. 

\par
\vspace{0.3em}

In addition to the asymptotic behavior of $\vv$-numbers, we also investigate that of local $\vv$-numbers and show in \Cref{thm.localVNum} that the local slope $\displaystyle\lim_{n \to \infty} \vv_\pp(I^{(n)})/n$ exists for any associated prime $\pp$ of a graded ideal $I$ given as an intersection of symbolic powers of distinct prime ideals. 
However, \Cref{ex.localVNum} shows that this limit may not be equal to $\ahat(I)$. 
\par
\vspace{0.3em}

Beyond its geometric implications for fat point schemes, our asymptotic results have applications to algebraic coding theory. 
The original motivation for the $\vv$-number came from the study of minimum distances of evaluation codes associated with sets of projective points and related classes of graded ideals; see \cite{CSTPV20,GMOSV24,DFKT24}. 
Here we connect the global and local asymptotic $\vv$-numbers with \emph{multiplicity codes}, which evaluate polynomials together with their Hasse derivatives up to a prescribed order \cite{KSY14}. 
The collection of these derivative values of total order up to $n-1$, computed in local coordinates and a local trivialization, is called a \emph{jet of order $n-1$}.

For a nonempty finite set $Z\subseteq\PP^N(\mathbb F_q)$ with defining ideal $I_Z$, degree-$e$ jet evaluation gives a linear code $\C(Z,n,e)$ with kernel $(I_Z^{(n)})_e$. In \Cref{prop.CodeThresholds}, we show that $\vv(I_Z^{(n)})$ is precisely the first degree at which a nonzero word supported at one point exists whose jet lies entirely in the highest-order derivative layer. 
We call such a word a \emph{socle word}. By \Cref{cor.LocalCodeAsymptotics} the global asymptotic threshold for the occurrence of socle word is $\ahat(I_Z)$, while the threshold for the occurrence of socle word at $P_i$ has slope $\lambda_i=\displaystyle\lim_{n\to\infty}\frac{\vv_{\pp_i}(I_Z^{(n)})}{n}$.

Another threshold, which is for an arbitrary one-point-supported word, denoted $\mu(n)$, can be smaller as \Cref{lem.muAsymp} gives $\displaystyle\lim_{n\to\infty} \mu(n)/n =\min_i\ahat(I_{Z\setminus\{P_i\}})$.

We distinguish the \emph{block metric}, which treats each jet as one symbol, from the \emph{flattened metric}, which counts individual scalar coordinates.
Our threshold concerns the prescribed socle-support condition, not the first occurrence of small flattened relative distance; see \Cref{rem.flatconstant}. 
For fixed $0<\epsilon<1$, \Cref{cor.Codes} shows that the degrees $e_n=\lfloor(1-\epsilon)\vv(I_Z^{(n)})\rfloor$ give eventually injective evaluation maps with limiting \emph{information rate}
\[
 \lim_{n\to\infty}R(\C(Z,n,e_n))
 =(1-\epsilon)^N\frac{\ahat(I_Z)^N}{|Z|}.
\]
\Cref{prop.twosideddistance} bounds the block distance using Waldschmidt constants of subconfigurations. 
For Cartesian grids, which were originally used in the construction of multiplicity codes, \Cref{ex.grid} gives limiting information rate $(1-\epsilon)^N$ and limiting \emph{relative distance} at least $\epsilon$, with the number of blocks fixed.

Finally, because \Cref{cor.VNumFat} applies to arbitrary fat point schemes, the same viewpoint extends naturally to jet-evaluation codes with unequal multiplicities, where the points contribute blocks of different sizes. 
These connections, together with a brief discussion of possible extensions to \emph{general multiplicity codes} \cite{MFLMRS25}, are developed in \Cref{sec.Codes}.

\par
\vspace{0.3em}

Beyond asymptotic limits, we establish an exact relationship between the local $
\vv$-numbers and the Castelnuovo-Mumford regularity. We prove that $\reg(S/I) = \max_{\pp \in \operatorname{Ass}(I)} \vv_{\pp}(I)$ for a set of reduced points in $\mathbb{P}^N$, where $S=\kk[\PP^N]$ in \Cref{prop.VNumvsReg1}. 
We also investigate explicit point configurations to study the structural behavior of the functions $\vv(I^{(n)})$ and $\vv_\pp(I^{(n)})$. 
Let $I(n; j)$ denote the primary decomposition of $I^{(n)}$ where the multiplicity of the $j$-th associated prime is reduced by $1$. 
We show in \Cref{prop.VeryGenFat} that for the defining ideal $I$ of general points, $\vv_{\pp_j}(I^{(n)}) = \alpha(I(n; j))$ for any fixed $n$, and this holds for all $n$ for very general points. 
To illustrate the dichotomy of the $\vv$-number's growth, in \Cref{sec.Fermat}, we present a case study of the \emph{Fermat configuration} of $12$ points and $9$ lines in $\mathbb{P}^2$. We compute explicitly the functions $\vv$-numbers and local $\vv$-numbers illustrating the fact that $\vv(I^{(n)}), \vv_\pp(I^{(n)})$ are quasi-linear as the corresponding symbolic Rees algebra is Noetherian, see \cite{NS15}. 
In stark contrast, as mentioned above, for an ideal $I$ of $s \ge 10$ very general points, $s$ is not a perfect square, $\vv(I^{(n)})$ cannot be a quasi-linear function.    

\par
\vspace{1em}
\noindent
{\bf Acknowledgments.}
The author thanks Hiram H. L\'opez for helpful suggestions and comments on the coding theory part of the paper. The author thanks Rafael Villarreal for pointing out that another proof of \Cref{prop.VNumvsReg1} was previously obtained in \cite{GMOSV24}; and thanks Alexandra Seceleanu for her suggestions that led to \Cref{rem.AlgProof}. The author greatly benefits from discussions with Michael DiPasquale and Alexandra Seceleanu regarding \Cref{quest.StrictIncreaseAlpha}. The author also thanks Sankhaneel Bisui for useful discussions; and Michael DiPasquale, T\`ai Huy H\`a, as well as \c{S}tefan Toh\u{a}neanu for their helpful comments and suggestions on the early draft of this paper. The author acknowledges support from the AMS-Simons Travel Grant.

\section{Preliminaries}
\label{sec.prelim}

Let $S = \kk[x_0, \ldots, x_N]$ be a standard graded polynomial ring over a perfect field $\kk$. 
We will assume throughout that all ideals are non-zero, proper ideals and points in $\PP_\kk$ are $\kk$-rational. 
Let $I$ be a graded ideal of $S$. 
The set of associated primes of $I$ is denoted by $\Ass(I)$. One can define the $\vv$-number of $I$ locally at each associated prime $\pp$ of $I$ as 
\[
\vv_\pp(I) := \min \{d \ge 0 \mid \exists f \in S_d \text{ with } (I : f) = \pp\},
\]
and the (global) $\vv$-number of $I$ as
\[
\vv(I):=\min_\pp \{\vv_\pp(I) \mid \pp \in \Ass(I) \}.
\]

For a nonzero graded module $M$, we denote
$\alpha(M)=\min\{d\mid M_d\neq 0\}$ the initial degree of $M$. It is well known, for example, \cite[Lemma 2.3.1]{BoH}, that the limit $\displaystyle \lim_{n \rightarrow \infty} \dfrac{\alpha(I^{(n)})}{n}$ exists and is called the Waldschmidt constant of $I$, denoted $\ahat(I)$.

We now recall a useful result for computing the $\vv$-number as well as local $\vv$-numbers of a graded ideal in a polynomial ring from \cite[Theorem 1]{GRV21}. For the case where the ring is a finitely generated $\NN$-graded algebra domain over a Noetherian ring, see \cite[Lemma 1.2]{Con24}. Here, the set of maximal elements of $\Ass(I)$
with respect to inclusion is denoted by ${\rm Max}(I)$.

\begin{theorem}[Theorem 1 \cite{GRV21}]
    \label{thm.VNumComp}
    Let $S = \kk[x_0, \ldots, x_N]$ and $I$ a graded ideal in $S$. Then
    \begin{enumerate}
        \item For every $\pp \in \Ass(I)$, we have $\vv_\pp(I) \ge \alpha((I : \pp)/I)$ with equality if $\pp \in {\rm Max}(I)$.
        \item If $I$ has no embedded primes, then $\vv(I) = \min \{ \alpha((I : \pp)/I) \mid \pp \in \Ass(I)\}$.
    \end{enumerate}
\end{theorem}

\begin{definition}
 	Let $R$ be a commutative ring and let $I \subseteq R$ be an ideal. For $n \in \NN$, the $n$-th symbolic power of $I$ is defined to be
 	$$I^{(n)} = \bigcap_{\pp \in \Ass(I)} \left(I^nR_\pp \cap R\right).$$
 \end{definition}

There is also a notion of symbolic powers in which the set $\Min(I)$ of minimal primes is used in place of the set $\Ass(I)$ of associated primes in the definition. 
In the case of defining ideals of points, or, more generally, ideals with no embedded primes, these two notions of symbolic powers agree. 
It is well-known that if $\mathcal{Z}= m_1P_1+m_2P_2+\cdots +m_sP_s \subset \mathbb{P}^N$ is a fat point scheme and $\pp_i \subseteq S$ is the defining ideal of $P_i$ then $I = \pp_1^{m_1} \cap \dots \cap \pp_s^{m_s}$, the ideal defining $\mathcal{Z}$, has no embedded primes and $\Ass(I)={\rm Max}(I) = \{\pp_1,\pp_2, \ldots ,\pp_s \}$. 
Furthermore, for any $n$, the $n$-th symbolic power is given by, 
	$$I^{(n)} = \pp_1^{nm_1} \cap \dots \cap \pp_s^{nm_s}.$$

By the celebrated Zariski-Nagata theorem, when $\kk$ is perfect and $I \subset S$ is a radical ideal, for all $n \in \NN$, $I^{(n)}=I^{\langle n \rangle}$, where $I^{\langle n \rangle}$ is the so called differential power of $I$ and consists of all $f\in R$ such that $\delta(f)\in I$ for every differential operator $\delta$ of order at most $n-1$, see \cite[Section 2]{D+18} for more details.
In our context of a polynomial ring over a field $\kk$, the $k$-th order differential operators are given by 
$$D^{(a_1, \ldots, a_n)} = \frac{1}{a_1!} \frac{\partial^{a_1}}{\partial x_1^{a_1}} \cdots \frac{1}{a_n!} \frac{\partial^{a_n}}{\partial x_n^{a_n}}: (a_1,\ldots ,a_n) \in \NN^n, a_1+\cdots +a_n=k.$$
In particular, over a field $\kk$ of characteristic $0$, differential operators are (multiple of) the usual partial derivatives, while over positive characteristic fields, differential operators are Hasse derivatives, see, for instance, \cite[Remark 2.7]{D+18}.
\par
\vspace{0.3em}

For the defining ideal of fat points $I = \bigcap_{k=1}^s \pp_k^{m_k} \subset S$, we will denote by $I(n; j)$ the ideal defining the fat point scheme with multiplicity $nm_j-1$ at $P_j$ and multiplicity $nm_k$ at $P_k$ for all $k \neq j$:
\[
I(n; j) = \pp_1^{nm_1} \cap \ldots \cap \pp_j^{nm_j-1} \cap \ldots \cap \pp_s^{nm_s}.
\]

Applying \Cref{thm.VNumComp} to this case, we obtain the following. 

\begin{proposition}
    \label{prop.VNumPoints}
    Let $I = \bigcap_{k=1}^s \pp_k^{m_k} \subset S = \kk[x_0, \ldots, x_N]$ be the defining ideal of a fat point scheme $\mathcal{Z}= m_1P_1+m_2P_2+\cdots +m_sP_s \subset \mathbb{P}^N$. Let $I^{(n)}$ denote the $n$-th symbolic power of $I$. For any $n\in \NN$ we have: 
    \begin{enumerate}
        \item for any $j=1,\ldots,s$, the ${\rm v}$-number of $I^{(n)}$ at $\pp_j$ is given by
        \begin{align*}
            \vv_{\pp_j}(I^{(n)}) &=\min \{ \deg(f) : f \in I(n; j) \setminus I^{(n)} \}.
        \end{align*}
        \item the ${\rm v}$-number of $I^{(n)}$ is given by:
        \begin{align*}
            \vv(I^{(n)}) &=\min_{j=1, \ldots, s} \min \{ \deg(f) : f \in I(n; j) \setminus I^{(n)} \}.
        \end{align*}
    \end{enumerate}
\end{proposition}

\begin{proof}
    For every $n$, we have $\Ass(I^{(n)})=\Ass(I)={\rm Max}(I^{(n)})$. The first part of the Proposition is now true by \Cref{thm.VNumComp} and the fact that $I^{(n)}:\pp_j = I(n;j)$ for all $j=1,\ldots ,s$. The second part follows as $\vv(I^{(n)}) = \min_{\pp \in \text{Ass}(I^{(n)})} \vv_{\pp}(I^{(n)}) = \min_{\pp \in \text{Ass}(I)} \vv_{\pp}(I^{(n)}) $.
\end{proof}

\begin{corollary}
    \label{cor.vNum&alpha}
    Let $I = \bigcap_{k=1}^s \pp_k^{m_k}$ be the defining ideal of a set of fat points in $\mathbb{P}^N$. Then for each $n\in \NN$, there is an inequality
    \[
    \vv(I^{(n)}) \ge \alpha(I^{(n)})-1.
    \]
\end{corollary}
\begin{proof}
    By \Cref{prop.VNumPoints}, for any $j$, we have $\vv_{\pp_j}(I^{(n)}) \ge \alpha(I(n; j))$. Let $L \in \pp_j$ be a linear form that vanishes at $P_j$. For any $f\in I(n; j)$, we have $f \cdot L \in I^{(n)}$. This shows that $\alpha(I(n; j))+1 \ge \alpha(I^{(n)})$, as desired.
\end{proof}

\begin{remark}
    \label{rem.VNumNotAlpha}
    The equality $\vv_{\pp_j}(I^{(n)})=\alpha(I(n;j))$ is not true in general, even for a set of reduced points. 
    For example, consider $3$ distinct points lying on a single line in $\mathbb{P}^2$ and let $I$ be their defining ideal. We see that $\vv_\pp(I) = 2$ for any $\pp$ but $\alpha(I(1; j)) = 1$ for any $j=1,2,3$. 
    However, as we will see in \Cref{sec.verygeneral}, for any fixed $n$, $\vv_{\pp_j}(I^{(n)})=\alpha(I(n;j))$ is true for a set of general points and the equality is true for every $n$ for a set of very general points.
\end{remark}

The concepts of $\vv$-numbers, local $\vv$-numbers, and conductor degrees are deeply interconnected through the geometric notion of separators. 
For a finite set of reduced points $Z$, the conductor degree \cite{Or81} of a point $P \in Z$ is defined as the least degree of a separator of $P$ in $Z$, that is, a hypersurface that passes through all points of $Z$ except $P$. 
Algebraically, this is equivalent to finding a form $F$ of degree equal to $\vv_\pp(I_Z)$, where $I_Z$ and $\pp$ are the defining ideal of $Z$ and $P$, respectively. 
$\vv(I_Z)$ is therefore the minimum of these conductor degrees across all points in $Z$. 
This framework naturally extends to the notion of separators for fat points. 
In \cite{GMV10}, a separator of the fat point $P_i$ of multiplicity $m_i$ in the fat point scheme $\Z = m_1P_1 + \dots + m_iP_i + \dots + m_sP_s$ is defined as any form $F$ such that $F \in I_{\Z'} \setminus I_\Z$, where $I_\Z'$ is the defining ideal of the scheme $\Z' = m_1P_1 + \dots + (m_i - 1)P_i + \dots + m_sP_s$, where the multiplicity of $P_i$ is reduced by one. 
Algebraically, the minimal degree of such a separator (of $P_i$ in $\Z$) is equal to $\vv_{I_{P_i}}(I_\Z)$, and the $\vv(I_\Z)$ is equal to the minimal separator degree across the entire fat point scheme.

%%%%%%%%%%%%%%%%%%%%%%%%%%%%%%%%%%%%%%%%%%
%%%%%%%%%%%%%%%%%%%%%%%%%%%%%%%%%%%%%%%%%%

\section{${\rm V}$-numbers and regularity}
\label{sec.vnumandreg}

Let $I=\bigcap_{i=1}^s \pp_i$ be the defining ideal of a reduced set of points. 
It was shown in \cite[Theorem 4.10]{CSTPV20} that $\vv_{\pp}(I) \le \reg(S/I)$ for every $\pp \in \Ass(I)$. 
In the following, we will show that $\reg(S/I) = \max_{j} \{\vv_{\pp_j}(I)\}$.  
This shows the precise relationship between $\reg(S/I)$ and the local $\vv$-numbers, which we use to separate each point from the points and the rest. 
In the proof, we include another argument using the interpolation for the inequality $\vv_{\pp}(I) \le \reg(S/I)$. This interpolation argument will also be used to prove the other direction.

\begin{proposition}
    \label{prop.VNumvsReg1}
    Let $Z = \{P_1, \dots, P_s\} \subset \mathbb{P}^N$ be a set of distinct, reduced points and $I = I_Z$ be its defining ideal. Then: $${\rm reg}(S/I)= \max_{j} \{\vv_{\pp_j}(I)\}.$$
\end{proposition}

\begin{proof}
    For any degree $d$, assume that the first non-zero coordinate of each point $P_i$ is $1$ (this makes the evaluation $f(P_i) \in \kk$ well-defined for any homogeneous polynomial $f$) and consider the linear map that evaluates a polynomial at every point in $Z$:
    \begin{align*}
        \phi_d: S_d &\longrightarrow \kk^s \\
        f &\longmapsto (f(P_1), f(P_2), \dots, f(P_s))
    \end{align*}
    We have $\ker \phi_d = I_d$ and ${\rm Im} (\phi_d) \cong (S/I)_d$. 
    For a 0-dimensional scheme, the regularity is the smallest integer $m$ such that the Hilbert function stabilizes. 
    Equivalently, it is the smallest $m$ such that the evaluation map $\phi_d$ is surjective  for all $d \ge m$, see, for instance, \cite[Proposition 5.4]{DNS23} or \cite[Section 4]{Eisenbud}:
    $$\reg(S/I) = \min \{ m \in \mathbb{Z} \mid \phi_d \text{ is surjective } \forall d \ge m \}.$$
    Let $m = \text{reg}(S/I)$. By definition, the map $\phi_m: S_m \to \kk^s$ is surjective. 
    Fix a point $P_j$, we wish to show $\vv_{\pp_j}(I) \le m$. 
    Since $\phi_m$ is surjective, there exists $G \in S_m$ such that $\phi_m(G) = \mathbf{e}_j$ where $\mathbf{e}_j \in \kk^s$ is the $j$-th standard basis vector. 
    Hence, $G(P_j) = 1 \ne 0$ and $G(P_k) = 0$ for all $k \ne j$. Thus, $G \in (I : \pp_j)$ (that is, $G$ is a separator for the point $P_j$ in $Z$). 
    By \Cref{thm.VNumComp}, we have
    $$\vv_{\pp_j}(I) \le \deg(G) = m = \text{reg}(S/I).$$
    Since this is true for all $\pp_j$, we get $\max_{j} \{\vv_{\pp_j}(I)\} \le \text{reg}(S/I)$. \par
\vspace{0.3em}
Conversely, we will show that $\phi_m$ is surjective for $m = \max_{j} \{\vv_{\pp_j}(I)\}$ as for 0-dimensional schemes, surjectivity at degree $m$ implies surjectivity for all $d > m$. 
By definition, for each $P_j$, there exists a separator $f_j$ of degree $d_j = \vv_{\pp_j}(I)$. 
Note that by definition of $m$, $d_j \le m$. 
We construct separators of the points $P_j$ in $Z$ of degree $m$. If $d_j = m$ then $F_j = f_j$ is a separator of $P_j$ in $Z$ of degree $m$. 
Otherwise, suppose $d_j < m$. 
Pick a linear form $L_j \in S_1$ such that $L_j(P_j) \neq 0$. 
We then have $F_j = f_j \cdot (L_j)^{m - d_j}$ is a separator of $P_j$ of degree $m$ since $F_j(P_j) = f_j(P_j) \cdot (L_j(P_j))^{m-d_j} \neq 0$, and for $i \neq j$, $F_j(P_i) = 0$. Let $v_j = \phi_m(F_j) \in \kk^s$. By construction, each $v_j$ has a non-zero entry at the $j$-th position and zeros everywhere else. Thus,
these $s$ vectors $v_1,\ldots ,v_s$ are linearly independent in $\kk^s$. Since $\{v_1, \dots, v_s\} \subseteq {\rm Im}(\phi_m)$, we have ${\rm Im}(\phi_m) = \kk^s$.
Therefore, $\phi_m$ is surjective, hence, 
$\text{reg}(S/I) \le m$ as desired.
\end{proof}

\begin{example}
    \label{ex.MaxLocVNum}
    Let $S = \kk[x, y, z]$. Consider a set of $4$ points $Z = \{P_1, P_2, P_3, P_4\} \subset \mathbb{P}^2$ where $P_1 = [1:0:0]$, $P_2 = [0:1:0]$, $P_3 = [1:1:0]$, and $P_4 = [0:0:1]$.  Let $I=I_Z$ the defining ideal of $Z$. 
    Note that $P_1, P_2$, and $P_3$ all lie on the line $z = 0$ but the point $P_4$ does not. 
    Thus, the linear form $f = z$ is a separator of $P_4$ in $Z$, hence $\vv_{\pp_4}(I) = 1$. Since $P_1, P_2$, and $P_3$ all lie on the line, the separator of each point must have degree at least $2$. 
    One can check that $F = x(x - y)$ is a separator of $P_1$ in $Z$. Thus, $\vv_{\pp_1}(I) = 2$. Similarly, $\vv_{\pp_2}(I) = \vv_{\pp_3}(I) = 2$. Therefore $\vv(I)=1$, whereas, $\max_j \{\vv_{\pp_j}(I) \} = 2 = \reg(S/I)$.
\end{example}

The equality ${\rm reg}(S/I)= \max_{j} \{v_{\pp_j}(I)\}$ may not hold in general when $I$ is the defining ideal of a fat point scheme, even if it is the symbolic power of the defining ideal of reduced points (fat points with equal multiplicities).

\begin{example}
    \label{ex.MaxVNumNeReg2}
     Consider a set of $2$ distinct points $Z = \{P_1, P_2\} \subset \mathbb{P}^2$. Let $I = I_Z^{(2)} = \pp_1^2\cap \pp_2^2$ where $\pp_i$ is the defining ideal of the point $P_i$, $i=1,2$. 
     We can construct a separator of $P_1$ of degree $2$ as $F = L_{12} \cdot L_{2}$ where $L_{12}$ is the line passing through $P_1$ and $P_2$ and $L_{2}$ is a line passing through $P_2$ but not $P_1$. This shows that $\vv_{\pp_1}(I) \le 2$. 
     Clearly, a separator of $P_1$ cannot have degree $1$ as it must vanish to order at least $2$ at $P_2$. Thus, $\vv_{\pp_1}(I) = 2$. By symmetry, $\vv_{\pp_2}(I)=2$.
     Therefore $\max_{j} \{\vv_{\pp_j}(I)\} = 2$. On the other hand, one can check that $ \text{reg}(S/I) = 3$. 
\end{example}

\begin{remark}
    \label{rem.AlgProof}
    We thank Rafael Villarreal for pointing out that \Cref{prop.VNumvsReg1} was previously known. Another proof of this result was obtained in \cite[Lemma 3.2 (d)]{GMOSV24} using the language of indicator functions.
    
    We provide another proof for \Cref{prop.VNumvsReg1} when $\kk$ is infinite. The following algebraic argument is given by Alexandra Seceleanu. 
    Note that $\vv_{\pp_j}(I)$ is the minimal degree of separators of the point $P_j$ in $Z$. These degrees of separators are precisely the degrees of the generators of the socle of any linear Artinian reduction for $S/I$, see, for instance, \cite{Baz05}. 
    Since the regularity of $S/I$ equals the maximum socle degree of its Artinian reduction, the result follows. However, this algebraic argument relies on the existence of a regular element of degree $1$ to form the Artinian reduction. 
    While guaranteed over any infinite field, such an element may not exist over finite fields. Our proof in \Cref{prop.VNumvsReg1} provides an approach that is valid independently of the field $\kk$.
    \par
    \vspace{0.3em}
    From an interpolation perspective, the Hilbert function $H_Z(t)=H(S/I,t)$ measures the number of independent conditions the points in $Z$ impose on polynomials of degree $t$. 
    For a reduced scheme $Z$, $\vv_{\pp}(I)$ is exactly the degree at which the point $P$ imposes a condition independent of $Z \setminus \{P\}$, causing a jump $H_Z(t) = H_{Z \setminus \{P\}}(t) + 1$. 
    The regularity is the degree at which the Hilbert function finally stabilizes, meaning every point has asserted its independence. Consequently, the regularity is the maximum of all local $\vv$-numbers. 
    However, if $\Z$ is a fat point scheme, separating a point with multiplicity $m \ge 2$ requires distinguishing its highest-order infinitesimal data (partial derivatives), which causes the degree of the fat point scheme to only decrease by $1$. 
    In computing $\vv_\pp(I_\Z)$, the ideal quotient $(I : \pp)$ reduces the multiplicity of $P$ by $1$, which causes the degree of $\Z$ to generally drop by much more than $1$, more precisely, by $\deg(m_jP_j)-\deg((m_j-1)P_j)=\binom{m_j+N-2}{N-1}$.
    Therefore, the local v-numbers only capture the separation of the final infinitesimal layer, not the total stabilization of the Hilbert function. In this setting, the proper framework for interpolation requires the jet separation map 
    $$\phi_d: S_d \to \bigoplus_{i=1}^s (S/\pp_i^{m_i})_d = \bigoplus_{i=1}^s (\text{Jets of order } m_i-1 \text{ at } P_i)$$ as shown in equidimensional case in \cite[Proposition 5.4]{DNS23}.

    \end{remark}
%%%%%%%%%%%%%%%%%%%%%%%%%%%%%%%%
%%%%%%%%%%%%%%%%%%%%%%%%%%%%%%%%

\section{Asymptotic ${\rm v}$-numbers of symbolic powers}
\label{sec.asympvnum}

In this section, we will show that $\lim_{n \to \infty} \vv(I^{(n)})/n = \ahat(I)$ for any graded ideal $I$ with no embedded primes. In particular, this holds for the defining ideal of any fat point scheme in a projective space. We also obtain sharp bounds on $\vv$-numbers in terms of initial degrees.

We first prove the following auxiliary results. Our aim is to show that the sequence $\alpha(I^{(n)})$ is a strictly increasing sequence in characteristic $0$ and for radical ideals in positive characteristics. This is true for ideals with no embedded primes in characteristic $0$ by \cite[Proposition 13]{EM97}. We slightly improve the result as follows.

\begin{lemma}
    \label{lem.Derivation}
    For any graded ideal $I \subset S = \kk[x_0, \dots, x_N]$ and any first order differential operator $D=D^{(e_i)} = \frac{\partial}{\partial x_i}$, we have $D(I^{(n)}) \subseteq I^{(n-1)}$. 
\end{lemma}
\begin{proof}
    Let $F\in I^{(n)}$ and fix $\pp\in\Ass(I)$. Since $F\in I^nS_\pp\cap S$,
    there is $s\notin\pp$ with $sF\in I^n$. Applying $D$ and using the Leibniz
    rule,
    \[
    s\,D(F)=D(sF)-D(s)\,F .
    \]
    Here $D(sF)\in D(I^n)\subseteq I^{n-1}$, while $F\in I^nS_\pp\subseteq
    I^{n-1}S_\pp$ gives $D(s)\,F\in I^{n-1}S_\pp$. Hence $s\,D(F)\in
    I^{n-1}S_\pp$, and as $s$ is a unit in $S_\pp$ we get
    $D(F)\in I^{n-1}S_\pp\cap S$. Since $\pp\in\Ass(I)$ was arbitrary,
    $D(F)\in\bigcap_{\pp\in\Ass(I)}\bigl(I^{n-1}S_\pp\cap S\bigr)=I^{(n-1)}$.
\end{proof}

\begin{proposition}
    \label{prop.AlphaStrictIncrease}
    For any graded ideal $I$ when ${\rm char} \ \kk=0$ or any radical, graded ideal $I$ when ${\rm char}\ \kk=p>0$, we have $\alpha(I^{(n-1)}) < \alpha(I^{(n)})$ for all $n\ge 1$.
\end{proposition}

\begin{proof}
    Let $F \in I^{(n)}$ be a homogeneous polynomial of minimal degree $d = \alpha(I^{(n)})$.
    If char $\kk=0$, then by the Euler formula for homogeneous polynomials, there exists a first order differential operator $D$ such that $D(F) \ne 0$. By \Cref{lem.Derivation}, we have $\alpha(I^{(n-1)}) \le \deg D(F) = \alpha(I^{(n)})-1$.
    \par
    \vspace{0.3em}
    Now suppose that char $\kk=p>0$, and assume for contradiction that there exists a minimal index $n \ge 1$ such that $\alpha(I^{(n)}) = \alpha(I^{(n-1)}) = d$. 
    By \Cref{lem.Derivation}, for $i=0,\ldots ,N$, write $D_i= D^{(e_i)}$ where $e_i$ is the $i$-th standard basis vector. Then the Hasse derivative $D_i(F) \in I^{(n-1)}$. Since $\deg D_i(F)=d - 1$, we have $D_i(F) = 0$ for all $i=0, \dots, N$. 
    Thus, $F = G^p$ for some $G\in S$. For every minimal prime $P_j$ of $I$, the localization $S_{P_j}$ is a regular local ring whose maximal ideal is $\mm_j = I S_{P_j}$. 
    Since $F = G^p \in I^{(n)}$, its image in the local ring belongs to $\mm_j^{(n)}=\mm_j^n$ in $S_{P_j}$. Note that in a regular local ring $(R,\mm)$, the $\mm$-adic order function $v(.)$ defined as $v(f)=\sup \{k \mid f \in \mm^k \}$ for $f\in R$ is a discrete valuation, see \cite[Theorem 6.7.9]{SH06}. It follows that symbolic powers of radical ideals in polynomial rings have a valuational criterion for membership.
    More precisely, taking the $\mm_j$-adic valuation $v_j$ gives $v_j(G^p) \ge n$. Thus, $$p \cdot v_j(G) \ge n \implies v_j(G) \ge \left\lceil \frac{n}{p} \right\rceil.$$
    
    Let $k = \lceil n/p \rceil$. Because $v_j(G) \ge k$ for every minimal prime $P_j$, we have $G \in I^{(k)}$. 
    This implies $\alpha(I^{(k)}) \le \deg(G) = \frac{d}{p}$.
    Using the subadditivity of initial degrees of symbolic powers, we get
    $$p \alpha(I^{(k)}) \le d = \alpha(I^{(n-1)}) \le \alpha(I^{(k)}) + \alpha(I^{(n-1-k)}),$$
    therefore, 
    $$\alpha(I^{((p-1)k)}) \le (p-1)\alpha(I^{(k)}) \le \alpha(I^{(n-1-k)}).$$

    Denote $B = (p-1)k$ and $A = n-1-k$. If $A \le 0$, then $n-1 \le k$. Hence, $\alpha(I^{(A)}) = \alpha(I^{(0)}) = 0$. However, since $B \ge 1$, we have $\alpha(I^{(B)}) > 0$, a contradiction. Suppose $A > 0$. If $B > A$, then $\alpha(I^{(B)}) \ge \alpha(I^{(A)})$, thus, $\alpha(I^{(B)}) = \alpha(I^{(A)})$. But this implies that $\alpha(I^{(A)})=\alpha(I^{(A+1)})$, contradicting the assumption that $n$ is the minimal index such that $\alpha(I^{(n)}) = \alpha(I^{(n-1)})$ as $A\le n-2$. Therefore, $B\le A$. But this implies that $pk \le n-1$, hence, $n \le pk \le n-1$, a contradiction.  
\end{proof}

We are now ready to prove the first main result of the paper.

\begin{theorem}
    \label{thm.AsympV=Wald}
    For the defining ideal $I=\bigcap_{k=1}^s \pp_k$ of a set $Z$ of reduced points in $\mathbb{P}^N$, the following limit exists and the equality holds:
    $$ \lim_{n \to \infty} \frac{\vv(I^{(n)})}{n} = \ahat(I).$$
\end{theorem}

\begin{proof}
    We claim that there exists a constant $C>0$ such that $\vv(I^{(n)}) \le \alpha(I^{(n-1)}) + C$ for every $n$. For each $n$, since $\alpha(I^{(n-1)}) < \alpha(I^{(n)})$ by \Cref{prop.AlphaStrictIncrease}, if we pick $F \in I^{(n-1)}$ a minimal degree form then $F\notin I^{(n)}$. This implies that there exists some $1\le k \le s$ so that $F$ vanishes at $P_k$ to order exactly $n-1$ and vanishes at $P_j$ to order at least $n-1$ for all $j\ne k$. Let $H$ be a separator of $P_k$ in $Z$ of minimal degree. Then the form $G=FH$ vanishes at all the points $P_j$ to order at least $n$ for all $j \neq k$, and vanishes at $P_k$ to order exactly $n-1$. This shows that $G\in I(n; k) \setminus I^{(n)}$. Thus,
    \[
    \vv(I^{(n)}) \le \vv_{\pp_k}(I^{(n)}) \le \deg(G) = \alpha(I^{(n-1)}) + \deg(H) \le \alpha(I^{(n-1)}) + C,
    \]
    where $C$ be the maximum degree among all separators of $P_i$ in $Z$ of minimal degrees. Note that $C$ is independent of $n$. Therefore, combining with \Cref{cor.vNum&alpha}, for every $n \in \NN$, we have
    \[
    \frac{\alpha(I^{(n)})-1}{n} \le \frac{\vv(I^{(n)})}{n} \le \frac{\alpha(I^{(n-1)}) + C}{n}
    \]
    Since $\displaystyle\lim_{n \to \infty} \frac{\alpha(I^{(n)})-1}{n}=\lim_{n \to \infty} \frac{\alpha(I^{(n-1)}) + C}{n}=\ahat(I)$, the limit $\displaystyle \lim_{n \to \infty} \frac{\vv(I^{(n)})}{n}$ also exists and is equal to $\ahat(I)$ as desired.
\end{proof}

\begin{remark}
    \label{rem.CisReg}
    Using the argument in the proof of \Cref{thm.AsympV=Wald}, as a byproduct, we obtain the following inequality for defining ideals of reduced points:
    \[
    \vv(I^{(n)}) \le \alpha(I^{(n-1)}) + \reg(S/I), \forall n.
    \]
    In fact, since the separator $H$ has minimal degree, we have $\deg(H)\le \vv_{\pp_k}(I)$. Thus, $C \le \max_j \{ \vv_{\pp_j}(I) \} = \reg(S/I)$ by \Cref{prop.VNumvsReg1}. The results for the Fermat ideal in \Cref{prop.indegJ3/I3} shows that the above inequality is sharp.
\end{remark}

\begin{remark}
    \label{rem.NotLin}
    Since $\displaystyle \lim_{n \to \infty} \frac{\vv(I^{(n)})}{n} = \ahat(I)$, we should not expect the function $\vv(I^{(n)})$, even for defining ideals of sets of reduced points in $\PP^2_\CC$, to be eventually quasi-linear if Nagata's conjecture is true since the conjecture asserts that $\ahat(I)= \sqrt{s}$ for $s\ge 10$ very general points in $\PP^2_\CC$.
\end{remark}

We can generalize \Cref{thm.AsympV=Wald} to defining ideals of fat points, and, in fact, to a more general setting as we shall see. Note that the proof of \Cref{thm.AsympV=Wald} relies on the fact that $\alpha(I^{(n)})$ form a strictly increasing sequence. However, we were unable to decide whether this holds true for non-radical ideals in positive characteristic. This seems, somewhat surprising, never be mentioned in the literature. We raise the following question.

\begin{question}
    \label{quest.StrictIncreaseAlpha}
    Let $I$ be a graded ideal of $S$. Is it true that $\alpha(I^{(n-1)}) < \alpha(I^{(n)})$ for all $n\ge 1$?
\end{question}

Note that if $S$ is a singular ring, the above inequality may not hold. For example \cite{D+18}, if $S=\CC[x,y,z]/(xy-z^2)$ and $I=(x,z)$ then since $x\in I^{(2)}\setminus \mm I$, we have $\alpha(I)=\alpha(I^{(2)})=1$. We are unaware of any counterexample of the above question. 

\begin{remark}
    \label{rem.CharPObstruction}
    We discuss the \textit{only} obstruction for strict increase of the initial degrees in positive characteristic. 
    Let $\operatorname{char}\kk=p>0$ with $\kk$ perfect, and let $I\subset S$
    be any proper graded ideal. If $\alpha(I^{(n-1)})=\alpha(I^{(n)})=d$ for
    some $n\ge 1$, then $p\mid d$ and every homogeneous form of degree $d$ in
    $I^{(n)}$ is a $p$-th power $F=G^p$ with $G\in S$.
    In particular, $\alpha(I^{(n-1)})<\alpha(I^{(n)})$ holds
    whenever $p\nmid\alpha(I^{(n)})$.

    Indeed, let $F\in I^{(n)}$ be homogeneous of degree $d$. For each $i$,
    \Cref{lem.Derivation} gives $\partial_iF\in I^{(n-1)}$, and
    $\deg\partial_iF=d-1<\alpha(I^{(n-1)})$, so $\partial_iF=0$. Therefore
    $F\in\kk[x_0^p,\dots,x_N^p]$, and since $p\mid d$ and $\kk$ is perfect, we have
    $F=G^p$.
\end{remark}

Before proceeding to our main result, we provide another class of ideals (in positive characteristic) that gives an affirmative answer for \Cref{quest.StrictIncreaseAlpha}, that is, ideals of the form $I = \bigcap_{j=1}^s \pp_j^{(m_j)}$ where $\Min(I) = \Ass(I) = \{\pp_1,\ldots ,\pp_s \}$ and $m_j \ge 1$. This result also serves as an effort to obtain sharper bounds in our main result \Cref{thm.MainTheorem} for these cases.

\begin{proposition}    
\label{prop.StrictIncreaseIntersectionPowerPrimes}
    For any graded ideal $I = \bigcap_{j=1}^s \pp_j^{(m_j)}$ where $\Min(I) = \Ass(I) = \{\pp_1,\ldots ,\pp_s \}$ and $m_j \ge 1$, we have $\alpha(I^{(n-1)}) < \alpha(I^{(n)})$ for all $n \ge 1$.
\end{proposition}

\begin{proof}
    When char $\kk=0$, the result is immediate from \Cref{prop.AlphaStrictIncrease}. Suppose char $\kk=p>0$. 
    
    We consider the collection of ideals indexed by $t \in \mathbb{R}_{\ge 0}$ where
    $$I_t = \bigcap_{j=1}^s \pp_j^{(\lceil t m_j \rceil)}.$$
    Note that $I_n = I^{(n)}$ for any integer $n$. 
    It is clear that if $t \ge s$, then $I_t \subseteq I_s$, hence, $\alpha(I_t) \ge \alpha(I_s)$. 
    Moreover, since $\lceil tm_j \rceil + \lceil sm_j \rceil \ge \lceil (t+s)m_j \rceil$ for all $j=1,\ldots ,s$, we have $I_t \cdot I_s \subseteq I_{t+s}$. 
    Consequently, $\alpha(I_{t+s}) \le \alpha(I_t) + \alpha(I_s)$ for all $t,s \in \RR_{\ge 0}$.
    
    Assume for contradiction that there exists a minimal integer $n \ge 1$ such that $\alpha(I_n) = \alpha(I_{n-1}) = d$.  
    Using the same argument as in the proof of \Cref{prop.AlphaStrictIncrease}, for any $F \in I^{(n)}$ with minimal degree, then by \Cref{lem.Derivation}, $F = G^p$ for some $G \in S$.
    Taking the valuation $v_j$ in the regular local ring $S_{\pp_j}$ gives $v_j(G^p) \ge nm_j$. Thus, $v_j(G) \ge \lceil n m_j / p \rceil$.
    This means $G \in I_{n/p}$, hence, $\alpha(I_{n/p}) \le \deg(G) = d/p$. 
    Using the subadditivity shown above, we get
    $$p\alpha(I_{n/p}) \le d = \alpha(I_{n-1}) \le \alpha(I_{n/p}) + \alpha(I_{n - 1 - n/p}) \implies (p-1)\alpha(I_{n/p}) \le \alpha(I_{n - 1 - n/p}).$$
    Denote $A_1 = (p-1)n/p$. Then $A_1-1 = n - 1 - n/p$.
    By subadditivity, $\alpha(I_{A_1}) \le (p-1)\alpha(I_{n/p})$. Thus, $\alpha(I_{A_1}) \le \alpha(I_{A_1-1})$.
    This implies $\alpha(I_{A_1-1}) = \alpha(I_{A_1})$. Furthermore, from the above chain of inequalities, we have
    \[
    \alpha(I_{A_1-1}) = \alpha(I_{A_1}) \le (p-1)\alpha(I_{n/p}) \le (p-1)d/p = d-d/p \le d-\alpha(I_{n/p}) \le \alpha(I_{A_1-1}), 
    \]
    therefore, we have the equalities $\alpha(I_{A_1}) = \alpha(I_{A_1-1}) = \frac{p-1}{p}d$.

    We can apply the above argument (for minimal degree generators of $I_n$) to any $F \in I_{A_1}$ with minimal degree, noting that the same argument as in the proof of \Cref{prop.AlphaStrictIncrease} can be extended to our setting. Specifically, write
    $E_j = \lceil (A_1-1) m_j \rceil$ for $j=1,\ldots ,s.$ 
    Then $I_{A_1-1} = \bigcap_{j=1}^s \pp_j^{(E_j)}$ and $I_{A_1} = \bigcap_{j=1}^s \pp_j^{(\lceil (A_1-1)m_j +m_j \rceil)} = \bigcap_{j=1}^s \pp_j^{(E_j + m_j)}$
    For any $D=D^{(e_i)}$ and $F \in I_{A_1}$, we have $v_j(F) \ge E_j + m_j$, hence, $$v_j(D^{(e_i)}(F)) \ge E_j + m_j - 1 \ge E_j, \forall i=0,\ldots, N, \forall j=1,\ldots ,s.$$
    This implies that $D^{(e_i)}(F) \in I_{A_1-1}$ and therefore, $F=Q^p$ for some $Q \in S$. Repeat this argument, we obtain two sequences $(A_k)_{k\in \NN}$ and $(d_k)_{k\in \NN}$ given by $A_k = \left(\frac{p-1}{p}\right)^k n$ and $d_k = \left(\frac{p-1}{p}\right)^k d$ such that 
    $\alpha(I_{A_k}) = \alpha(I_{A_k-1}) = \left(\frac{p-1}{p}\right)^kd.$
    Choose the last $K> 0$ with $A_K>1$ (so $A_{K+1}=\frac{p-1}{p}A_K\le 1$; note that $K\ge 2$ since $\alpha(I_1)=\alpha(I)>0=\alpha(I_0)$). We still have $\alpha(I_{A_K})=\alpha(I_{A_K-1})=d_K\ge 1$, and $\alpha(I_{A_K/p})\le d_K/p$. Then, with $A_K-1-\tfrac{A_K}{p}=A_{K+1}-1\le 0$ so that $\alpha(I_{A_{K+1}-1})=0$, $d_K=\alpha(I_{A_K-1})\le \alpha(I_{A_K/p})+\alpha(I_{A_{K+1}-1})=\alpha(I_{A_K/p})\le \dfrac{d_K}{p}$ forcing $d_K\le 0$, a contradiction.
\end{proof}

We now state and prove that a weaker condition than being strict increase on the symbolic initial degrees is already sufficient to our asymptotic result on $\vv$-numbers of symbolic powers of ideals with no embedded primes. 

\begin{proposition}
    \label{prop.AsympVGer}
    Let $I \subset S$ be a graded ideal with no embedded primes. Suppose that there exists $A>0$, independent of $n$, such that $\alpha(I^{(n-A)}) < \alpha(I^{(n)})$ for all $n\gg 0$. Then, there exist constants $C, C' > 0$, independent of $n$, such that for all $n \ge 1$
    $$\alpha(I^{(n)}) - C' \le \vv(I^{(n)}) \le \alpha(I^{(n-1)}) + C.$$
    Consequently, the following limit exists and the equality holds 
    $$\lim_{n \to \infty} \frac{\vv(I^{(n)})}{n} = \ahat(I).$$
\end{proposition}
    
\begin{proof}

Let $I=Q_1 \cap Q_2 \cap \ldots \cap Q_s$ be a minimal primary decomposition of $I$ and $\sqrt{Q_j}=\pp_j$, $j=1,\ldots ,s$.
Since $I$ has no embedded primes, for every $n\in \NN$, we have $I^{(n)}=Q_1^{(n)} \cap Q_2^{(n)} \cap \ldots \cap Q_s^{(n)}$.
Because $Q_j$ is $\pp_j$-primary, there exists an integer $c_j \ge 1$ such that $\pp_j^{c_j} \subseteq Q_j \subseteq \pp_j$.
Let $c=\max_j \{c_j\}$, we have $\pp_j^{c} \subseteq Q_j \subseteq \pp_j$ for all $j=1,\ldots ,s$.
\par
\vspace{0.3em}

Suppose that $\alpha(I^{(n-A)}) < \alpha(I^{(n)})$ for all $n\ge B$ for some fixed $B>0$. Fix some $n > B$. Pick $F \in I^{(n-A)}$ of minimal degree. 
Since $\alpha(I^{(n-A)}) < \alpha(I^{(n)})$, we have $F \notin I^{(n)}$, thus, there is some index $k$ such that $F \notin Q_k^{(n)}$. 
However, since $F \in I^{(n-A)}$, we know $F \in Q_j^{(n-A)}$ for all $j=1, \dots, s$. 
Let $H_k$ be of minimal degree such that $H_k \in \pp_j$ for all $j \neq k$, and $H_k \notin \pp_k$. 
Since $H_k \in \pp_j$, we have $H_k^{c A} \in \pp_j^{c A} \subseteq Q_j^A$. 
Therefore, for all $j \neq k$, $FH_k^{c A} \in Q_j^{(n-A)} Q_j^A \subseteq Q_j^{(n)}$.\par
\vspace{0.3em}

Since $F \in Q_k^{(n-A)}$, we have $Q_k^A \subseteq (Q_k^{(n)} : F)$. Moreover, because $H_k \notin \pp_k$ and $Q_k^{(n)}$ is $\pp_k$-primary, $H_k$ is a non-zero divisor in $S/Q_k^{(n)}$. This implies that
$$ \pp_k^{A c_k} \subseteq Q_k^A \subseteq (Q_k^{(n)} : F) = (Q_k^{(n)} : F H_k^{c A}). $$

Because $F \notin Q_k^{(n)}$ and $H_k \notin \pp_k$, we have $F H_k^{c A} \notin Q_k^{(n)}$, meaning $1 \notin (Q_k^{(n)} : F H_k^{c A})$. 
Therefore, there exists a maximal integer $d$, where $0 \le d < A c_k$, such that $\pp_k^d \not\subseteq (Q_k^{(n)} : F H_k^{c A})$ but $\pp_k^{d+1} \subseteq (Q_k^{(n)} : F H_k^{c A})$. 
Choose a homogeneous element $M_k \in \pp_k^d \setminus (Q_k^{(n)} : F H_k^{c A})$. 
Because $M_k \pp_k \subseteq \pp_k^{d+1} \subseteq (Q_k^{(n)} : F H_k^{c A})$, we have $F H_k^{c A} M_k \pp_k \subseteq Q_k^{(n)}$, while $F H_k^{c A} M_k \notin Q_k^{(n)}$. 
Let $D$ be the maximum degree of any minimal homogeneous generator across all $\pp_i$, $1\le i \le s$. 
Note that since $M_k$ can be chosen as a product of $d$ generators of $\pp_k$, its degree is bounded by      
$$\deg(M_k) \le d  D \le (A c_k - 1) D \le A c D.$$

Now let $G = F H_k^{c A} M_k$. 
We have $G \notin Q_k^{(n)}$ and $G \pp_k \subseteq Q_k^{(n)}$. 
Moreover, for all $j \neq k$, since $F H_k^{c A} \in Q_j^{(n)}$, we have $G \in Q_j^{(n)}$, hence $G \pp_k \subseteq Q_j^{(n)}$. Thus, $G \notin I^{(n)}$ but $G \pp_k \subseteq I^{(n)}$. 
We now verify that $(I^{(n)} : G) = \pp_k$. 
Clearly, $\pp_k \subseteq (I^{(n)} : G)$. 
Conversely, suppose $x \in (I^{(n)} : G)$. 
Then $x G \in I^{(n)} \subseteq Q_k^{(n)}$. Since $Q_k^{(n)}$ is $\pp_k$-primary and $G \notin Q_k^{(n)}$, we have that $x \in \sqrt{Q_k^{(n)}} = \pp_k$. 
Therefore, $(I^{(n)} : G) = \pp_k$. 
This implies that      
$$\vv_{\pp_k}(I^{(n)}) \le \deg(G) = \deg(F) + c A \deg(H_k) + \deg(M_k) \le \alpha(I^{(n-A)}) + c A \deg(H_k) + A c D$$
for all $n>B$.
Note that $\alpha(I^{(n-A)}) \le \alpha(I^{(n-1)})$. Let $C_1 = A c \max_j \{\deg(H_j)\} + A c D$ and 
$$C = \max \left( C_1, \max_{1 \le n \le B} \{ \vv(I^{(n)}) - \alpha(I^{(n-1)}) \} \right)$$
Note that $C$ is a finite constant that depends entirely on the primary decomposition of $I$ and $A, B$, and is independent of $n$. Thus, for all $n\ge 1$,
$$\vv(I^{(n)}) \le \vv_{\pp_k}(I^{(n)}) \le \alpha(I^{(n-1)}) + C.$$

On the other hand, generalizing the argument given in \Cref{cor.vNum&alpha}, for any $f\in (I^{(n)}:\pp_k)$, let $L_k \in \pp_k$ be an element of minimal degree. 
We then have $f L_k \in I^{(n)}$. This shows that $\vv_{\pp_k}(I^{(n)}) + \alpha(\pp_k) \ge \alpha(I^{(n)})$. 
Let $C'=\max_j \{\alpha(\pp_j) \}$, we obtain
$$\alpha(I^{(n)}) - C' \le \vv(I^{(n)}) \le \vv_{\pp_k}(I^{(n)}) \le \alpha(I^{(n-1)}) + C.$$
In particular, for every $n\ge 1$, 
$$ \frac{\alpha(I^{(n)})-C'}{n} \le \frac{\vv(I^{(n)})}{n} \le \frac{\alpha(I^{(n-1)}) + C}{n}.$$
This implies that the limit $\displaystyle \lim_{n \to \infty} \frac{\vv(I^{(n)})}{n}$ exists and is equal to $\ahat(I)$ as desired.
\end{proof}

We are now ready to state and prove the main result of the paper.

\begin{theorem}
    \label{thm.MainTheorem}
    Let $I \subset S$ be a graded ideal with no embedded primes. Then there exist finite constants $C, C' > 0$, independent of $n$, such that for all $n \ge 1$:
        $$\alpha(I^{(n)}) - C' \le \vv(I^{(n)}) \le \alpha(I^{(n-1)}) + C.$$
    Consequently, the following limit exists and the equality holds: 
        $$\lim_{n \to \infty} \frac{\vv(I^{(n)})}{n} = \lim_{n \to \infty} \frac{\alpha(I^{(n)})}{n} = \ahat(I).$$
\end{theorem}

\begin{proof}
    By \Cref{prop.AsympVGer}, it suffices to show the existence of such number $A$. By \cite[Theorem 1.1(a)]{HH02}, we have $I^{((h+k)n)}\subseteq(I^{(k+1)})^n$ for all $n\geq1$ and $k\geq0$, where $h$ denotes the largest height of any associated prime of $I$. This implies $\alpha\left(I^{(n(h+k))}\right)\geq n\alpha(I^{(k+1)})$. Dividing by $n$ and letting $n\to\infty$, we get $(h+k)\,\ahat(I)\geq \alpha(I^{(k+1)})$. Thus, for $n\geq1$,
    $$\alpha(I^{(n)})\leq(n+h-1)\,\ahat(I)<(n+h)\,\ahat(I)\leq\alpha(I^{(n+h)}).$$
    This concludes the proof.
\end{proof}

We chose to state \Cref{prop.AsympVGer} as an effort to obtain sharper bounds in our main result as we do not know if the choice $A=h$ is optimal. It would be interesting to investigate the optimality of such choice of $A$.

We now derive the following immediate consequence for fat point ideals.

\begin{corollary}
    \label{cor.VNumFat}
    For the defining ideal $I=\bigcap_{k=1}^s \pp_k^{m_k}$ of a set of fat points in $\mathbb{P}^n$, the following limit exists and the equality holds:
    $$\lim_{n \to \infty} \frac{\vv(I^{(n)})}{n} = \ahat(I).$$
\end{corollary}

\begin{proof}
    For each $k$, the ideal $\pp_k$ is a complete intersection, thus, $\pp_k^n=\pp_k^{(n)}$ for all $n\in \NN$. The result now holds by \Cref{thm.MainTheorem}.
\end{proof}

One might wonder about the asymptotic behavior of the local $\vv$-numbers of symbolic powers of a graded ideal with no embedded primes. We will show that $\lim_{n \to \infty} \frac{\vv_{\pp}(I^{(n)})}{n}$ still exists when $I$ is an intersection of symbolic powers of distinct prime ideals, but the limit might not be equal to that of the $\vv$-number, even for ideals defining reduced points.

\begin{theorem}
    \label{thm.localVNum}
    Let $I = \bigcap_{j=1}^s \pp_j^{(m_j)}$ be a graded ideal where $\Min(I) = \Ass(I) = \{\pp_1,\ldots ,\pp_s \}$ and $m_j \ge 1$. For any $\pp \in \Ass(I)$, the limit $\displaystyle \lim_{n \to \infty} \frac{\vv_{\pp}(I^{(n)})}{n}$ exists.
\end{theorem}

\begin{proof}
    Fix any $k=1,\ldots , s$, write $\pp=\pp_k$, we show that the sequence $\{ \vv_{\pp}(I^{(n)}) \}_{n\in \NN}$ is almost subadditive in the sense that there exists a constant $c$ such that for every $n,m\in \NN$, 
    \[
    \vv_{\pp}(I^{(n+m)}) \le \vv_{\pp}(I^{(n)}) + \vv_{\pp}(I^{(m)}) + c,
    \]
    where $c$ is independent of $n$ and $m$. Note that $I^{(n)} = \bigcap_{j=1}^s \pp_j^{(nm_j)}$.
    %Let $I = \bigcap_{P \in \text{Ass}(I)} P$ be a minimal primary decomposition of $I$, then $I^{(n)} = \bigcap_{P \in \text{Ass}(I)} P^{(n)}$ for every $n$. 
    %Fix any $\pp \in \Ass(I)$ and
    Let $v_n = \vv_{\pp}(I^{(n)})$ for each $n\in \NN$. 
    Let $F, G$ be polynomials of degree $v_n$ and $v_m$, respectively, such that $(I^{(n)} : F) = (I^{(m)} : G) = \pp$. 
    Then $F \notin \pp^{(nm_k)}$. 
    Furthermore, for any $\pp_j \in \text{Ass}(I) \setminus \{\pp\}$, let $x\in \pp \setminus \pp_j$, we have $F x \in I^{(n)} \subseteq \pp_j^{(nm_j)}$, therefore, $F \in \pp_j^{(nm_j)}$ as $\pp_j^{(nm_j)}$ is $\pp_j$-primary. 
    Similarly, $G \notin \pp^{(mm_k)}$ but $G \in \pp_j^{(mm_j)}$ for every $\pp_j \in \text{Ass}(I) \setminus \{\pp\}$. \par
    \vspace{0.3em}
    Pick a homogeneous element $L \in \pp \setminus \pp^{(2)}$. Let $c = \deg(L)$. 
    Note that $c$ is only dependent on $\pp$. Define $H = F G L$. We claim $(I^{(n+m)} : H) = \pp$. 
    Indeed, we have 
    $$H \pp = F G (L \pp) \subseteq F G \pp^2 = (F \pp)(G \pp) \subseteq I^{(n)} I^{(m)} \subseteq I^{(n+m)}.$$
    
    Conversely, we wish to show that $(I^{(n+m)} : H) \subseteq \pp$. 
    Since any $x \in (I^{(n+m)} : H)$ satisfies $xH \in I^{(n+m)} \subseteq \pp^{((n+m)m_k)}$, and because $\pp^{((n+m)m_k)}$ is $\pp$-primary, it suffices to show that $H \notin \pp^{((n+m)m_k)}$. 
    Localize $S$ at $\pp$ and denote $\mm = \pp S_{\pp}$. 
    Since $S_{\pp}$ is a regular local ring, as in the proof of \Cref{prop.AlphaStrictIncrease}, the $\mm$-adic order is a valuation. 
    For each $f\in S$, denote by $\overline{f}$ its image in $S_{\pp}$.
    
    Because $F \pp \subseteq I^{(n)}$, we have $\overline{F} \mm \subseteq \mm^{nm_k}$, hence, $\ord_{\mm}(\overline{F}) \ge nm_k - 1$. 
    Since $F \notin \pp^{(nm_k)}$, $\overline{F}\notin \mm^{nm_k}$, thus, the order is exactly $nm_k - 1$. 
    Similarly, $\ord_{\mm}(\overline{G}) = mm_k - 1$. 
    Because $L \in \pp \setminus \pp^{(2)}$, $\overline{L} \in \mm \setminus \mm^2$, meaning $\ord_{\mm}(\overline{L}) = 1$. 
    Therefore $\ord_{\mm}(\overline{H}) = nm_k + mm_k - 1$. 
    This shows that $\overline{H} \notin \mm^{(n+m)m_k}$, thus, $H \notin \pp^{((n+m)m_k)}$. On the other hand, $H=FGL \in \pp_j^{((n+m)m_j)}$ for all $j\ne k$.
    
    Therefore, we have $v_{n+m} \le \deg(H) = \deg(F) + \deg(G) + \deg(L) = v_n + v_m + c$. Define the shifted sequence $a_n = v_n + c$. We have $$(a_{n+m} - c) \le (a_n - c) + (a_m - c) + c \implies a_{n+m} \le a_n + a_m.$$
    
    The sequence $\{a_n\}$ is non-negative and subadditive. By Fekete's Lemma, $\lim_{n \to \infty} \frac{a_n}{n}$ exists. Since $c$ is constant, $\lim_{n \to \infty} \frac{v_n}{n}$ also exists.   
\end{proof}

The following example shows that the slopes of the local $\vv$-numbers $\displaystyle \lim_{n \to \infty} \frac{\vv_{\pp_k}(I^{(n)})}{n}$ might be strictly greater than $\ahat(I)$.

\begin{example}
    \label{ex.localVNum}
    Let $L_1$ and $L_2$ be two distinct lines in $\mathbb{P}^2$ intersecting at a point $Q$. 
    Consider three distinct points $P_1, P_2, P_3$ on $L_1 \setminus \{Q\}$ and three distinct points $P_4, P_5, P_6$ on $L_2 \setminus \{Q\}$. Let $I = I_{P_1} \cap \dots \cap I_{P_6} \cap I_Q$ be the ideal of these $7$ points. 
    For each $n\in \NN$, because $L_1^n L_2^n$ vanishes to order $n$ at all $7$ points, $L_1^n L_2^n \in I^{(n)}$, thus, $\alpha(I^{(n)}) \le 2n$.
    Conversely, suppose that $F \in I^{(n)}$ has degree $m < 2n$. 
    Write $F = L_1^a L_2^b H$, where $a, b \ge 0$ and the remaining curve $H$ does not contain $L_1$ or $L_2$ as a component. 
    Note that $a+b\le m$. Because $H$ does not contain $L_1$, we can apply Bezout's Theorem to the intersection of $H$ and $L_1$ strictly away from $Q$ to get 
    $$m - a - b = H \cdot L_1 \ge \sum_{i=1}^3 \ord_{P_i}(H) \ge 3(n - a).$$
    This implies $2a - b \ge 3n - m$.
    Similarly, intersecting $H$ with $L_2$ yields $2b - a \ge 3n - m$. 
    Adding the two inequalities, we get $a+b\ge 6n-2m$. But this gives $m\ge 6n-2m$, or equivalently, $m\ge 2n$, a contradiction. Therefore $\alpha(I^{(n)}) = 2n$ for all $n$, hence, $\ahat(I)=2$.
    
    \par
    \vspace{0.3em}
    Let $G$ be a homogeneous polynomial of minimal degree $d = \vv_Q(I^{(n)})$. We have $\ord_{P_i}(G) \ge n$ for $i = 1, \dots, 6$ and $\ord_Q(G) = n - 1$. By Bezout's Theorem, the intersection multiplicity 
    $$G \cdot L_1 \ge \sum_{i=1}^3 \ord_{P_i}(G) + \ord_Q(G) \ge 3n + (n - 1) = 4n - 1.$$
    Thus, $\deg(G) \ge 4n-1$ or $L_1$ is a component of $G$ with multiplicity $a_1$. Suppose the latter case happens, write $G = L_1^{a_1} H$, the remaining curve $H$ has degree $d - a_1$, and its intersection multiplicity drops by $a_1$ at each point on $L_1$. Thus
    $$d - a_1 \ge 3(n - a_1) + (n - 1 - a_1) = 4n - 1 - 4a_1 \implies 3a_1 \ge 4n - 1 - d$$
    By the same reasoning for $L_2$, if $\deg(G) < 4n-1$, the line $L_2$ must be a component of $G$ with multiplicity $a_2$ satisfying
    $3a_2 \ge 4n - 1 - d$.
    Because $G$ contains $L_1^{a_1} L_2^{a_2}$ and the lines intersect at $Q$, the order of $G$ at $Q$ is at least $a_1 + a_2$. However, we require the exact order at $Q$ to be $n - 1$, hence, $a_1 + a_2 \le n - 1$. This implies
    $$n - 1 \ge \frac{4n - 1 - d}{3} + \frac{4n - 1 - d}{3} = \frac{8n - 2 - 2d}{3},$$
    equivalently,
    $d \ge \frac{5n+1}{2}.$ Therefore, in any case, $\vv_Q(I^{(n)}) > \frac{5n}{2}$, thus, $\lim_{n \to \infty} \frac{\vv_{Q}(I^{(n)})}{n} > \ahat(I)$. 
\end{example}

It would be interesting to know if \Cref{thm.MainTheorem} and \Cref{thm.localVNum} are still true for graded ideals (with embedded primes) and for other important graded families of ideals, and if the sequences of local $\vv$-numbers of symbolic powers of an ideal are almost subadditive. Note that by the inequalities in \Cref{thm.MainTheorem} and the subadditivity of the symbolic initial degree sequence, the $\vv$-number sequence is almost subadditive. 

%%%%%%%%%%%%%%%%%%%%%%%%%%%%%%%
%%%%%%%%%%%%%%%%%%%%%%%%%%%%%%%

\section{Very general points}
\label{sec.verygeneral}

Recall that for the ideal of fat points $I = \bigcap_{k=1}^s \pp_k^{m_k}$, we denote $I(n; j) = \pp_j^{n m_j - 1} \cap \bigcap_{i \neq j} \pp_i^{n m_i}$. In this section, we shall show that for any fixed $n$, the equality $\vv_{\pp_j}(I^{(n)})=\alpha(I(n;j))$ holds for all $j=1,\ldots ,s$ if the scheme is supported on a set of general points, hence, the same equalities for all $n$ hold if the scheme is supported on a set of very general points. This also implies the corresponding formula for the $\vv$-numbers.

\begin{proposition}
    \label{prop.VeryGenFat}
     Suppose $\kk$ is an uncountable field of characteristic $0$. Let $Z = \{P_1, \ldots, P_s\} \subset \mathbb{P}^N$ be a set of very general points, and let $I = \bigcap_{k=1}^s \pp_k^{m_k}$ be the defining ideal of the fat point scheme $\Z=m_1P_1+\cdots+m_sP_s$ with $m_k \ge 1$. Then, for any $n \ge 1$ we have: 
    \begin{enumerate}
        \item for any $j=1,\ldots,s$, the $\vv$-number of $I^{(n)}$ at $\pp_j$ is given by
        \begin{align*}
            \vv_{\pp_j}(I^{(n)}) =\alpha( I(n; j));
        \end{align*}
        \item the $\vv$-number of $I^{(n)}$ is given by:
        \begin{align*}
            \vv(I^{(n)}) =\min_{j=1, \ldots, s} \alpha( I(n; j)).
        \end{align*}
    \end{enumerate}
\end{proposition}

\begin{proof}
    It suffices to show the first claim, as the second follows immediately from the definition of $\vv$-number. 
    By \Cref{prop.VNumPoints}, we have $\vv_{\pp_j}(I^{(n)}) \ge \alpha(I(n; j))$ holds for any configuration of points. Fix some $n \in \NN$, $j\in \{1,\ldots ,s \}$, and let $d_{n,j} = \alpha(I(n; j))$. 
    We aim to show that for a fat point scheme whose underlying set of points consists of $s$ general points, there exists a form $F$ of degree $d_{n,j}$ such that $F \in (I(n; j))_{d_{n,j}}$ but $F \notin (I^{(n)})_{d_{n,j}}$. 
    \par
    \vspace{0.3em}
    
    First, without loss of generality, assume $j=s$ so that we are analyzing the local $\vv$-number at $P_s$. 
    Let $P_1, \dots, P_{s-1} \in \mathbb{P}^N$ be fixed general points and let $X = P_s \in \mathbb{P}^N$ be a generic point. 
    Let $V \subset S_{d_{n,s}}$ be the vector space of homogeneous polynomials of degree $d_{n,s}$ vanishing to order at least $n m_i$ at each $P_i$ for $i < s$. 
    Let $W_{\text{relaxed}}(X), W_{\text{strict}}(X) \subset V$ be the subspaces of polynomials vanishing to order at least $nm_s-1$ and $nm_s$ at $X$, respectively. 
    Note that $\dim(W_{\text{relaxed}}(X)) > 0$ for a generic $X$ by the definition of $d_{n,s}$. 
    We wish to show that $W_{\text{strict}}(X) \subsetneq W_{\text{relaxed}}(X)$. Write $k=nm_s-1$. If $k=0$, then $W_{\mathrm{relaxed}}(X)=V$, and since
    $V\neq0$, evaluation at a general point $X$ is not the zero map.
    Hence $W_{\mathrm{strict}}(X)\subsetneq W_{\mathrm{relaxed}}(X)$.
    We may therefore assume $k\ge 1$.
    \par
    \vspace{0.3em}

    Let $\dim(V) = r$. Fix a basis $\{F_1, \dots, F_r\}$ for $V$. We work in an affine chart $\mathbb{A}^N \subset \mathbb{P}^N$ containing $X$, with local coordinates $y = (y_1, \dots, y_N)$. For any multi-index $\alpha = (\alpha_1, \dots, \alpha_N)$, let $\partial^\alpha$ denote the corresponding formal partial derivative with respect to $y$. 
    For any point $Y \in \mathbb{A}^N$, we define the evaluation row vector of order $\alpha$ as
    $$R_\alpha(Y) = \Big( D^\alpha F_1(Y), \dots, D^\alpha F_r(Y) \Big) \in \kk^r.$$

    Note that a polynomial $F = \sum_{i=1}^r a_i F_i \in V$ vanishes to order at least $l$ at $Y$ if and only if the coefficient vector $a = (a_1, \dots, a_r)^T$ is orthogonal to $R_\alpha(Y)$ for all $|\alpha| \le l-1$. 
    Denote by $M_{\text{relaxed}}(Y)$ and $M_{\text{strict}}(Y)$ the matrices whose rows are $R_\alpha(Y)$ for all $|\alpha| \le k-1$ and for all $|\alpha| \le k$, respectively. Then $W_{\text{relaxed}}(X)$ and $W_{\text{strict}}(X)$ are the nullspaces of $M_{\text{relaxed}}(X)$ and $M_{\text{strict}}(X)$, respectively.
    \par
    \vspace{0.3em}

    Assume for contradiction that $W_{\text{strict}}(X) = W_{\text{relaxed}}(X)$ for a generic point $X$. 
    This implies $\text{rank}(M_{\text{strict}}(X)) = \text{rank}(M_{\text{relaxed}}(X))=p>0$. Thus, there exists a $p \times p$ minor of $M_{\text{relaxed}}(Y)$ whose determinant $D(Y)$ is non-zero at $X$. 
    We define $U \subset \mathbb{A}^N$ to be the Zariski open set $D(Y) \neq 0$. 

    On $U$, the $p$ rows of this minor form a basis for the row space of $M_{\text{relaxed}}(Y)$. 
    Let $B \subset \{ \alpha \mid |\alpha| \le k-1 \}$ be the set of $p$ multi-indices corresponding to these rows. 
    Then, for any multi-index $\beta$ with $|\beta| = k$, the row $R_\beta(Y)$ can be uniquely written as
    $$R_\beta(Y) = \sum_{\alpha \in B} c_\alpha(Y) R_\alpha(Y)$$
    for all $Y \in U$. 
    Note that by Cramer's rule, $c_\alpha(Y)$ are rational functions whose denominator is $D(Y)$. 
    Thus, the $c_\alpha(Y)$ are regular functions on $U$, meaning we may apply formal partial derivatives to them without leaving the ring of regular functions on $U$.
    Applying $\frac{\partial}{\partial y_i}$ to the above equality yields
    $$R_{\beta + e_i}(Y) = \sum_{\alpha \in B} \frac{\partial c_\alpha}{\partial y_i}(Y) R_\alpha(Y) + \sum_{\alpha \in B} c_\alpha(Y) R_{\alpha + e_i}(Y),$$
    where $e_i \in \NN^N$ denotes the $i$-th standard basis multi-index. 
    Clearly, the terms in the first sum belong to the row space of $M_{\text{relaxed}}(Y)$. 
    For the second sum, since $\alpha \in B$, the new order is $|\alpha + e_i| \le k$. 
    If $|\alpha + e_i| \le k-1$, $R_{\alpha + e_i}(Y)$ is a row of $M_{\text{relaxed}}(Y)$; otherwise, if $|\alpha + e_i| = k$, our assumption $W_{\text{strict}}(X) = W_{\text{relaxed}}(X)$ implies that $R_{\alpha + e_i}(Y)$ belongs to the row space of $M_{\text{relaxed}}(Y)$. 
    By induction on the order of the formal differential operators, the rows $R_\gamma(Y)$ for all multi-indices $\gamma$ of arbitrarily high order are contained in the row space of $M_{\text{relaxed}}(Y)$ for every point $Y \in U$.\par
    \vspace{0.3em}

    If a vector $a=(a_1,\ldots ,a_r) \in \kk^r$ belongs to the nullspace of $M_{\text{relaxed}}(X)$, the induction guarantees it is orthogonal to the rows $R_\gamma(X)$ of all orders. 
    This means the polynomial $F = \sum_{i=1}^r a_i F_i \in V$ has the property that $(D^\gamma F)(X) = 0$ for all $\gamma$. 
    Because $F$ has finite degree $d$, and $\text{char}(\kk) = 0$, every formal Taylor coefficient of $F$ centered at $X$ is identically zero. 
    This implies that $F=0$, meaning $W_{\text{relaxed}}(X) = \{0\}$, which is a contradiction. This shows $W_{\text{strict}}(X) \subsetneq W_{\text{relaxed}}(X)$ on an open dense subset $U \subseteq \PP^N$.

    \par
    \vspace{0.3em}

    Let $D = \binom{d+N}{N}$. For any configuration $\mathcal{C} = (P_1, \dots, P_s) \in (\mathbb{P}^N)^s$, we have two evaluation matrices similar to what we defined above: the matrices $M_{\text{relaxed}}(\mathcal{C})$ and $M_{\text{strict}}(\mathcal{C})$, whose nullspaces are $(I(n; j))_d$ and $(I^{(n)})_d$, respectively. 
    We wish to show that on an open dense subset of $(\mathbb{P}^N)^s$,
    \[
    \text{rank}(M_{\text{relaxed}}(\mathcal{C})) < \text{rank}(M_{\text{strict}}(\mathcal{C})).
    \]
    
    Note that since matrix rank is lower semi-continuous in the Zariski topology, $\text{rank}(M_{\text{relaxed}}(\mathcal{C}))$ and $\text{rank}(M_{\text{strict}}(\mathcal{C}))$ achieve their maximal (generic) values on an open dense subset $\Omega$ of $(\mathbb{P}^N)^s$. 
    Assume by contradiction that $\text{rank}(M_{\text{relaxed}}(\mathcal{C})) = \text{rank}(M_{\text{strict}}(\mathcal{C}))$ on $\Omega$. 
    Since generic fibers of $\Omega$ are also dense and open, if we fix a general choice of the other $s-1$ points, there exists a non-empty Zariski open dense subset $\Omega_j \subset \mathbb{P}^N$ such that for any choice of the $j$-th point $X \in \Omega_j$, the entire configuration lies inside $\Omega$. 
    But by the argument above, this implies that $\text{rank}(M_{\text{relaxed}}(X)) = \text{rank}(M_{\text{strict}}(X))$ on an open dense subset of $\PP^N$, contradicting what we have shown earlier.\par
    \vspace{0.3em}
    
    Therefore, for any fixed $n$ and $j$, there exists an open dense subset $U_{n,j}$ of $(\mathbb{P}^N)^s$ such that $(I(n; j))_d \setminus (I^{(n)})_d \ne \emptyset$, hence, $\vv_{\pp_j}(I^{(n)}) =\alpha( I(n; j))$. 
    Because the intersection $\bigcap_{j=1}^s U_{n,j} \subset (\mathbb{P}^N)^s$ is open and dense, this shows that for general points, $\vv(I^{(n)}) =\min_{j=1, \ldots, s} \alpha( I(n; j))$ for any fixed $n$. 
    Lastly, for all $n \ge 1$ and all $j \in \{1, \dots, s\}$, we define the set of very general configurations as the countable intersection    
    $\Tilde{U} = \bigcap_{n=1}^{\infty} \bigcap_{j=1}^s U_{n,j}.$
    Because $(\mathbb{P}^N)^s$ is an irreducible algebraic variety over an uncountable field, $\Tilde{U}$ remains dense. For any configuration of $s$ points in this dense subset, we have the desired formulas for the global and local $\vv$-numbers.
\end{proof}

\begin{remark}
    \label{rem.GeneralPoints}
    \begin{enumerate}
        \item It would be interesting to know if the above result still holds for general points. Note that the result may not hold for points in linearly general position. For example, let $Z= \{P_1, \ldots ,P_6 \}$ be a set of $6$ distinct points lying on a smooth, irreducible conic curve in $\PP^2$ and $I$ its defining ideal. Then since $P_1,\ldots ,P_5$ uniquely define the conic, $\alpha(I(1; 6)) = 2$, while $\vv_{\pp_6}(I) = 3$.
        \item The above proof implies that $I(n;j)I(m;j) \not\subseteq I(n+m;j)$ for general points. However, it does not provide any information about the subadditivity of the sequence $(\vv_{\pp_j}(I^{(n)}))_n$.
    \end{enumerate}     
\end{remark}

%%%%%%%%%%%%%%%%%%%%%%%%%%%%%%%%%
%%%%%%%%%%%%%%%%%%%%%%%%%%%%%%%%%

\section{Fermat configurations}
\label{sec.Fermat}

The Fermat configuration $\mathcal{F}_3$ consists of $12$ points in $\PP_\CC^2$, where $9$ of those are all points whose each coordinate is a $3^{\rm rd}$ root of unity, namely, $P_{ab}=[1:\epsilon^a:\epsilon^b]$ with $0\le a,b\le 2$, and the coordinate points $A=[1:0:0],B=[0:1:0],C=[0:0:1]$. 
These points are intersections of $9$ lines $L_j$'s whose equations are given by: $$x-\epsilon^k y=0, y- \epsilon^k z=0, z- \epsilon^k x=0$$ 
for $k=0,1,2$. 
This configuration possesses high symmetry: each of the above lines contains exactly $4$ points and each of the points is on exactly $3$ lines. 
The defining ideal is given by $I=(x(y^3-z^3),y(z^3-x^3),z(x^3-y^3))$. 
Denote $f=y^3-z^3,g=z^3-x^3,h=x^3-y^3$. Then 
$$I=(xf,yg,zh)=(f,g)\cap (x,y) \cap (y,z) \cap (z,x)$$
It is well-known that, since $f$ and $g$ form a regular sequence, for any $m\ge 1$ we have $$I^{(m)} = (f,g)^m\cap (x,y)^m \cap (y,z)^m \cap (z,x)^m.$$

Let $I(m;A)$ be the defining ideal for the subscheme $(m-1)A+mB+mC+\sum_{a,b} mP_{ab}$. 
Recall the following facts regarding the initial degree of $I^{(n)}$, see \cite{DHNSST15,MSS18,Ng23b}.
$$\alpha(I^{(3m)})=9m, \alpha(I^{(3m+1)})=9m+4, \alpha(I^{(3m+2)})=9m+8.$$

Using similar arguments given in \cite[Example 4.4]{MSS18} and \cite[Theorem 3.5]{Ng23b}, we have:
\begin{lemma}
    \label{lem.indegJ3}
    The following hold for all $m\in \NN$
    \begin{itemize}
        \item $\alpha(I(3m;A))=\alpha(I^{(3m)})=9m$,
        \item $\alpha(I(3m+1;A))=\alpha(I^{(3m+1)})=9m+4$,
        \item $\alpha(I(3m+2;A))=\alpha(I^{(3m+2)})-1=9m+7$.
    \end{itemize}
\end{lemma}

\begin{proof}
    We show the first statement; the other two can be shown similarly. 
    Since $I^{(3m)}\subseteq I(3m;A)$, we have $\alpha(I(3m;A))\le \alpha(I^{(3m)})=9m$. Suppose that $\alpha(I(3m;A))\le 9m-1$ for some $m\ge 1$. 
    Then there is a curve $\mathcal{D}$ of degree $9m-1$ vanishing to order at least $3m-1$ at $A$ and to order at least $3m$ at all other points in $\mathcal{F}_3$. Intersecting $\mathcal{D}$ with any of the $9$ lines $L_j$, since each line $L_j$ contains exactly $4$ points and $9m-1<3(3m)+3m-1$, we conclude by Bezout's theorem that each $L_j$ is a component of $\mathcal{D}$. 
    Hence, there exists a curve $\mathcal{D}'=\mathcal{D}- \sum_{j=1}^9 L_j$ of degree $9(m-1)-1$ vanishing to order at least $3(m-1)-1$ at $A$ and to order at least $3(m-1)$ at all other points. 
    Repeating this argument $(m-1)$ times, we eventually reduce to the case $m=1$, implying the existence of a curve $\mathcal{C} \in I(3;A)$ of degree $8$. However, intersect $\mathcal{C}$ with any of the $6$ lines not passing through $A$ yields the intersection multiplicity is $12>8$ and intersecting $\mathcal{C}$ with any of the $3$ lines passing through $A$ yields the intersection multiplicity is $11>8$. By Bezout's Theorem, all $9$ lines $L_j$ must be components of $\mathcal{C}$, a contradiction. 
    Thus $\alpha(I(3m;A))=\alpha(I^{(3m)})=9m$ for all $m$. The same argument applies to show the other two statements with the note that $\alpha(I(1;A))=4$ and $\alpha(I(2;A))=7$ and the fact that 
    \[
    zf^{m}g^{m+1}h^{m+1} \in (f,g)^{3m+2} \cap (x,y)^{3m+2} \cap (y,z)^{3m+1} \cap (z,x)^{3m+2} = I(3m+2;A).
    \]
\end{proof}

\begin{proposition}
    \label{prop.indegJ3/I3}
    For all $n\in \NN$, the following hold
    \[
    \vv_{A}(I^{(n)}) = \alpha(I(n;A)/I^{(n)}) = \begin{cases} 9m + 2 & \text{for } n=3m\\
    9m+4 & \text{for } n=3m+1 \\
    9m+7 & \text{for } n=3m+2
    \end{cases},
    \]
    where $\vv_A(I^{(n)})$ denotes the local $\vv$-number of $I^{(n)}$ at the defining ideal of $A=[1:0:0]$. 
\end{proposition}

\begin{proof}
    We will show that the only minimal generator with degree $9m$ of $I^{(3m)}$ is $f^mg^mh^m$, as is that of $I(3m;A)$, and furthermore, neither of them has minimal generators of degree $9m+1$. 
    (These imply that $[I^{(3m)}]_{9m} = [I(3m;A)]_{9m}$ and $[I^{(3m)}]_{9m+1} = [I(3m;A)]_{9m+1}$.) 
    We use the same argument as in Lemma \ref{lem.indegJ3} to show that for any $m\in \NN$, if there exists a curve $\mathcal{D}$ of degree $9m$ or $9m+1$ in $I(3m;A)$, we must have $\mathcal{D}=\mathcal{D}'+ \sum_{j=1}^9 (m-1)L_j$ and $\mathcal{D}'$ is a curve corresponding to an element of degree $9$ or $10$, respectively, in $I(3;A)$. 
    
    Let $\mathcal{C}$ be such a curve of degree $9$ or $10$. Intersecting $\mathcal{C}$ with any of the lines $L_j$, since $11 > 10>9$ and $12 >10> 9$, Bezout's Theorem implies all 9 lines are components of $\mathcal{C}$. Thus, the only elements of degree $9$ in $I(3;A)$ are $cfgh$ with $c\in \CC$ and all elements of degree $10$ in $I(3;A)$ are $Lfgh$ for some linear form $L$. Consequently, $I(3;A)$ does not have any minimal generators of degree 10, and $\mathcal{D}$ must be a multiple of $f^mg^mh^m$. 

    On the other hand, we observe that 
    \[
    y^2f^{m-1}g^mh^m(f-g), yzf^{m-1}g^mh^m(f-g), z^2f^{m-1}g^mh^m(f-g) \in I(3m;A) \setminus I^{(3m)}.
    \]
    We conclude the first equality of the proposition. For the second, note that $I(3m+2;A)$ has an element of degree $9m+7$:
    \[
    zf^{m}g^{m+1}h^{m+1} \in (f,g)^{3m+2} \cap (x,y)^{3m+2} \cap (y,z)^{3m+1} \cap (z,x)^{3m+2} = I(3m+2;A),
    \]
    while $\alpha(I^{(3m+2)}) = 9m+8>9m+7$.
    Lastly, we observe that the element
    \[
    x(f-g)f^mg^mh^m \in I(3m+1;A) \setminus I^{(3m+1)},
    \]
    has degree $9m+4$. This concludes the proof.
\end{proof}

Observe that the above results hold when replacing $A$ with $B=[0:1:0]$ or $C=[0:0:1]$ by simply permuting the variables. 
In particular, $\vv_A(I^{(n)})=\vv_B(I^{(n)})=\vv_C(I^{(n)})$ for all $n$. 
We now show that $\vv_{A}(I^{(n)}) = \vv_{{P_{ab}}}(I^{(n)})$ for all $n$ and other points $P_{ab}$. 
We will also denote $I(m;P_{ab})$ the defining ideal for the subscheme $\displaystyle mA+mB+mC+(m-1)P_{ab}+\sum_{(c,d) \ne (a,b)} mP_{cd}$.

\begin{lemma}
    \label{lem.indegJ3Pab}
    Recall that $P_{ab}=[1:\epsilon^a:\epsilon^b]$. The following hold for all $m\in \NN$
    \begin{itemize}
        \item $\alpha(I(3m;P_{ab}))=\alpha(I^{(3m)})=9m$,
        \item $\alpha(I(3m+1;P_{ab}))=\alpha(I^{(3m+1)})=9m+4$,
        \item $\alpha(I(3m+2;P_{ab}))=\alpha(I^{(3m+2)})-1=9m+7$.
    \end{itemize}
\end{lemma}

\begin{proof}
    The proof is identical to that of Lemma \ref{lem.indegJ3} with the notice that 
    $$\frac{f^{m+1}g^{m+1}h^{m+1}}{(z-\epsilon^b x)(\epsilon^a x-y)} \in ~ I(3m+2;P_{ab})\setminus I^{(3m+2)}.$$
\end{proof}

\begin{proposition}
    \label{prop.indegJ3/I3Pab}
    For all $n\in \NN$, the following hold
    \[
    \vv_{{P_{ab}}}(I^{(n)}) = \alpha(I(n;P_{ab})/I^{(n)}) = \begin{cases} 9m + 2 & \text{for } n=3m\\
    9m+4 & \text{for } n=3m+1 \\
    9m+7 & \text{for } n=3m+2
    \end{cases}.
    \]
\end{proposition}

\begin{proof}
    The proof is identical to that of Proposition \ref{prop.indegJ3/I3} noting that
    \[
     \frac{zf^{m+1}g^mh^m}{(\epsilon^by-\epsilon^az)(z-\epsilon^bx)} \in I(3m;P_{ab}) \setminus I^{(3m)},
    \]
    \[
     \frac{f^{m+1}g^mh^m}{(\epsilon^b y-\epsilon^a z)}(\epsilon^{a+b}x^2+\epsilon^{a}zx+yz) \in ~ I(3m+1;P_{ab}) \setminus I^{(3m+1)},
    \]
    and $\frac{f^{m+1}g^{m+1}h^{m+1}}{(z-\epsilon^b x)(\epsilon^a x-y)} \in ~ I(3m+2;P_{ab})\setminus I^{(3m+2)}$.
\end{proof}

\begin{corollary}   
    \label{cor.vNumFer3}
    For the Fermat ideal $I$ and any associated prime $\pp$ of $I$, we have 
    \[
    \vv_\pp(I^{(n)})= \vv(I^{(n)}) = \begin{cases} 9m + 2 & \text{for } n=3m\\
    9m+4 & \text{for } n=3m+1 \\
    9m+7 & \text{for } n=3m+2
    \end{cases}.
    \]
    In particular, $\vv_\pp(I^{(n)})= \vv(I^{(n)})$ is a quasi-linear function of $n$.
\end{corollary}

\begin{remark}
    \label{rem.Fermat}
     The above results illustrate that the formulas in \Cref{prop.VeryGenFat} no longer hold for Fermat configurations when $n=3m$. Furthermore, since $\reg(S/I)=4$, they also show that the inequality $\vv(I^{(n)}) \le \alpha(I^{(n-1)}) + \reg(S/I)$ in \Cref{rem.CisReg} is sharp when $n=3m+1$.
\end{remark}

%%%%%%%%%%%%%%%%%%%%%%%%%%%%%%%%%%%%%%%%%
%%%%%%%%%%%%%%%%%%%%%%%%%%%%%%%%%%%%%%%%%

% Replacement for Section 7 of the manuscript.
% Uses the existing preamble, theorem environments, macros, and bibliography.

\section{Applications to multiplicity codes}
\label{sec.Codes}

In this section, we connect the asymptotic behavior of the $\vv$-numbers of symbolic powers of ideals of points with multiplicity codes. 
Multiplicity codes were introduced by Kopparty, Saraf, and Yekhanin \cite{KSY14} by evaluating a polynomial together with its Hasse derivatives up to a prescribed order on affine grids. 
Here we consider the corresponding projective construction on an arbitrary finite set of points. 
We show that our global and local asymptotic $\vv$-numbers describe the degree thresholds at which a word supported at one point has nonzero jet lies entirely in its highest-order derivative layer. 
We also obtain formulas and bounds for the information rate and distances.
Throughout this section, $\kk=\mathbb F_q$. 
%For unexplained terminology we refer to \cite{TVN07,Toh24,KSY14,Kor14}.
\par
\vspace{0.3em}

We first recall some basic notions. A code of length $M$ over a finite alphabet $\Sigma$ is a subset $C\subseteq\Sigma^M$. 
The \emph{Hamming distance} between two words (i.e, elements of $C$) is the number of positions at which they differ, and the \emph{minimum distance} $\dist(C)$ is the least distance between distinct words. 
In our setting, $\Sigma$ is a nonzero finite-dimensional $\kk$-vector space and $C$ is a nonzero $\kk$-linear subspace of $\Sigma^M$.
Thus $\dist(C)$ is also the least \emph{weight} of a nonzero word, that is the number of nonzero symbols (coordinates) in that word. 
Note that a code of distance $d$ detects up to $d-1$ symbol errors and corrects up to $\lfloor(d-1)/2\rfloor$ symbol errors.

The efficiency of a code is measured by its \emph{information rate}. If $B=\dim_\kk\Sigma$, then it is defined by
\[
 R(C)=\frac{\log_{|\Sigma|}|C|}{M}
     =\frac{\dim_\kk C}{MB}.
\]
A central goal in coding theory is to construct codes with high information rate, large minimum distance relative to their length, and efficient decoding algorithms. 
Here we study information rates and distances through the geometry of the evaluation points and the asymptotic behavior of $\vv$-numbers and do not address the construction of decoding algorithms.

While minimum Hamming distance measures the error-correcting capability of a fixed code, its normalized form, the \emph{relative distance} $\delta(C)=\dist(C)/M$, is useful for comparing codes of different lengths.
For families whose lengths tend to infinity, a positive lower bound on relative distance guarantees correction of a positive fraction of symbol errors.
In our families, the block length is fixed while the alphabet grows, so relative distance remains a useful measurement, but the exact correction guarantee is still $\lfloor(\dist(C)-1)/2\rfloor$ symbol errors.
\par
\vspace{0.3em}
We first present our setup. We measure distances in two ways: in the \emph{block metric}, the entire jet at one point is one symbol, while in the \emph{flattened metric}, each $\kk$-coordinate is one symbol.

Let $N\ge 1$ and let $Z=\{P_1,\ldots,P_s\}\subseteq\PP^N_\kk$ be a set of distinct points. 
Let $\pp_i$ be the defining ideal of $P_i$ and $I=I_Z=\bigcap_{i=1}^s\pp_i\subseteq S=\kk[x_0,\ldots,x_N]$.
For $T\subseteq Z$, write $I_T=\bigcap_{P_i\in T}\pp_i$, with the conventions $I_\varnothing=S$, $\alpha(S)=0$, and $\ahat(I_\varnothing)=0$. 
By subadditivity, we have
\[
 \ahat(I_T)=\lim_{n\to\infty}\frac{\alpha(I_T^{(n)})}{n}
 =\inf_{n\ge 1}\frac{\alpha(I_T^{(n)})}{n},
 \text{ hence, } \alpha(I_T^{(n)})\ge  n\ahat(I_T) \ \forall n \in \NN.
\]

Fix $n\ge 1$ and $e\ge 0$. At each $P_i$, choosing a linear form $L_i$ such that $L_i(P_i)\ne 0$ then extending $L_i$ to a basis $\{M_1, \dots, M_N, L_i\}$ of $S_1$ where each $M_j(P_i) = 0$ defines affine coordinates $u_j = M_j / L_i$ centered at $P_i$.
For $F\in S_e$, let $f_{i,e}=F/L_i^e$ be its local representative. 
Since Hasse derivatives at $P_i$ are the coefficients of its Taylor expansion, $F\in\pp_i^n$ iff $ D^{(\boldsymbol\alpha)}f_{i,e}(P_i)=0$ for all $|\boldsymbol\alpha|<n$. 

The space of jets of order at most $n-1$ has dimension $B_n=\binom{n+N-1}{N}$. We define
\[
 \phi_{n,e}:S_e\longrightarrow(\kk^{B_n})^s,\qquad
 F\longmapsto\left(
 \big(D^{(\boldsymbol\alpha)}f_{i,e}(P_i)\big)_{|\boldsymbol\alpha|<n}
 \right)_{i=1}^s,
 \qquad \C(Z,n,e)=\im\phi_{n,e}.
\]
We call $\C(Z,n,e)$ the \emph{projective multiplicity code} of degree $e$ and multiplicity order $n$ on $Z$, with respect to the chosen local coordinates and trivializations. 
It is a $\kk$-linear code of block length $s$ over the alphabet $\kk^{B_n}$. One can check that $\ker\phi_{n,e}=(I^{(n)})_e$ and $\dim_\kk\C(Z,n,e)=\dim_\kk(S/I^{(n)})_e$.
Note also that the code is nonzero in every degree.

In the block metric, we regard the entire jet at each evaluation point as one symbol, hence, the alphabet is $\Sigma_n=\kk^{B_n}$ and the length is $s$. Thus
\[
 \wt_\blk(\phi_{n,e}(F))=\#\{i:F\notin\pp_i^n\},\qquad
 R(\C(Z,n,e))=\frac{\dim_\kk\C(Z,n,e)}{sB_n}.
\]
In particular, if $e<\alpha(I^{(n)})$, the evaluation map is injective and
$R(\C(Z,n,e))= \dfrac{\binom{e+N}{N}}{s\binom{n+N-1}{N}}$.

Alternatively, we count each derivative coordinate as a separate symbol. 
This gives the flattened code, whose length is $sB_n$. 
Its Hamming distance counts individual coordinates at which two words differ. Note that flattened codes still have the same information rate. 
We denote by $\delta_\blk=\dfrac{\dist_\blk}{s}$ and $\delta_{\mathrm{flat}}=\dfrac{\dist_{\mathrm{flat}}}{sB_n}$ the corresponding relative distances.

\begin{remark}
    \label{rem.metric}
One can check that $F\in\pp_i^n$ iff $ D^{(\boldsymbol\alpha)}F(P_i)=0$ for all $|\boldsymbol\alpha|<n$. The choices of local coordinates and trivializations allow us to define the map $\phi_{n,e}$. 
Changing these choices induces an invertible $\kk$-linear map within each jet block. Therefore, the kernel, dimension, and block distance of the code do not depend on these choices, whereas the flattened distance generally does.
\par
\vspace{0.3em}
The condition that a jet lies entirely in its highest-order derivative layer is also independent of these choices. 
Hence, a nonzero word supported at one point has $\delta_\blk=1/s$, while, if its remaining jet lies in this layer 
$\delta_{\mathrm{flat}} \le \dfrac{\binom{n+N-2}{N-1}}{s\binom{n+N-1}{N}}=\dfrac{N}{s(n+N-1)}$, which approaches zero as $n\to\infty$.
\end{remark}
\par
\vspace{0.3em}

Let $\mm_i$ be the maximal ideal of $\mathcal O_{\PP^N,P_i}$. The socle of $A_{i,n}=\mathcal O_{\PP^N,P_i}/\mm_i^n$ is $\Soc(A_{i,n})=\mm_i^{n-1}/\mm_i^n$.
We call a nonzero word supported only at $P_i$ a \emph{socle word supported at $P_i$} if its remaining jet belongs to this socle. 
Equivalently, all derivatives of orders below $n-1$ vanish at $P_i$. Recall that this condition is independent of the choices of coordinates and trivializations.

Let $v_i(n)=\vv_{\pp_i}(I^{(n)})$. To distinguish socle words from arbitrary one-block words, we define
\[
 \mu(n)=\min_i\min\{\deg F:F\text{ homogeneous},\
 F\in I_{Z\setminus\{P_i\}}^{(n)}\setminus I^{(n)}\}.
\]
Observe that $\mu(n)$ is finite. Indeed, fix $i$ and, for each $j\neq i$, choose a linear form $L_{ij}$ vanishing at $P_j$ but not at $P_i$.
Then $H_i=\prod_{j\neq i}L_{ij}^{\,n}$ vanishes to order at least $n$ at every $P_j$ with $j\neq i$, while $H_i(P_i)\neq0$. 
Thus $H_i\in I_{Z\setminus\{P_i\}}^{(n)}\setminus I^{(n)}$. Here we make the convention that the empty product is $1$.

%because a product of powers of linear forms can vanish to order at least $n$ at every other point without vanishing at $P_i$.

\begin{proposition}
    \label{prop.CodeThresholds}
$\C(Z,n,e)$ contains a socle word supported at $P_i$ iff $e\ge  v_i(n)$. Moreover, 
\[
 \dist_\blk(\C(Z,n,e))=1\Longleftrightarrow e\ge \mu(n) \text{ and } \mu(n)\le \vv(I^{(n)})=\min_i v_i(n).
\]
For every $e\ge \vv(I^{(n)})$,
\[
 \dist_{\mathrm{flat}}(\C(Z,n,e))\le \binom{n+N-2}{N-1},\qquad
 \delta_{\mathrm{flat}}(\C(Z,n,e))\le \frac{N}{s(n+N-1)}.
\]
\end{proposition}

\begin{proof}
Let $\pp$ be the defining ideal of a point and $F$ be a nonzero form of $\pp$-adic order $r < n$, we have $(\pp^n:F)=\pp^{n-r}$. 
Indeed, after a linear change of coordinates, $\pp$ is generated by $N$ variables, so its associated graded ring is an integral domain. 
Hence, $\ord_{\pp}(GF) = \ord_{\pp}(G) + r$ for any nonzero $G \in S$. Thus, $GF \in \pp^n$ iff $\ord_{\pp}(G) \ge n - r$, which is equivalent to $G \in \pp^{n-r}$.
Suppose $(I^{(n)}:F)=\pp_i$. Localizing this at each prime $\pp_j$, $j\ne i$, and using primaryness gives $F\in\pp_j^nS_{\pp_j}\cap S=\pp_j^n$, thus, $(I^{(n)} : F) = \pp_i$ holds iff $F \in \pp_j^n$, $\forall j \neq i$ and $(\pp_i^n : F) = \pp_i$. Therefore,
\[
 (I^{(n)}:F)=\pp_i\quad\Longleftrightarrow\quad
 F\in\bigcap_{j\neq i}\pp_j^n,
 \quad F\in\pp_i^{n-1}\setminus\pp_i^n.
\]
This shows that $v_i(n)$ is the least degree of a socle word at $P_i$.
By definition, $\mu(n)$ is the least degree of any one-block word. 
Moreover, multiplying a form $F$ by $L^{e-\deg F}$ with $L(P_i)\neq0$ preserves either property of giving a socle word or a one-block word. Thus each property holds in every degree at least $v_i(n)$. 
Since every socle word is a one-block word, $\mu(n)\le \min_i v_i(n)=\vv(I^{(n)})$.
Finally, a socle word has at most
$\dim_\kk\Soc(A_{i,n})=\binom{n+N-2}{N-1}$ nonzero scalar coordinates, proving the bound for $\dist_{\mathrm{flat}}$. Dividing by $sB_n$ proves the bound for $\delta_{\mathrm{flat}}$.
\end{proof}

\begin{remark}
    \label{rem.flatconstant}
The first occurrence of small flattened relative distance might still be below the $\vv$-number threshold. 
For example, if $Z\subseteq\{x_0\neq0\}$ and standard affine Hasse coordinates and the trivialization by $x_0^e$ are used, the form $x_0^e$ represents the constant polynomial $1$. 
Its word has one nonzero coordinate per block, so $\delta_{\mathrm{flat}}(\C(Z,n,e))\le \frac{1}{B_n}\longrightarrow 0$
for every choice of evaluation degrees as the multiplicity order grows.
\end{remark}

By \Cref{thm.AsympV=Wald,thm.localVNum}, the following limits exist:
\[
a:=\ahat(I)=\displaystyle\lim_{n\to\infty}\frac{\vv(I^{(n)})}{n}, \qquad \lambda_i:=\displaystyle\lim_{n\to\infty}\frac{v_i(n)}{n}.
\]
Our asymptotic results for the global and local $\vv$-numbers yield the following coding interpretation.

\begin{corollary}
    \label{cor.LocalCodeAsymptotics}
We have $\min_i\lambda_i=a$. Let $(e_n)$ be a sequence of nonnegative integers with $e_n/n\to c$. 
For each $i$, a socle word supported at $P_i$ exists for all $n\gg0$ if $c>\lambda_i$, and does not exist for all $n\gg0$ if $c<\lambda_i$.
Consequently, if $c\notin\{\lambda_1,\ldots,\lambda_s\}$, its possible supporting points are eventually exactly $\{P_i:\lambda_i<c\}$.
Globally, socle words supported at one point are eventually absent for $c<a$ and present for $c>a$. 
%At $c=\lambda_i$, the limits alone do not decide eventual existence of socle words at $P_i$.
\end{corollary}

\begin{proof}
Clearly, $\min_i\lambda_i=\displaystyle\lim_{n\to\infty}\min_i\frac{v_i(n)}n=a$.
The other claim follows by comparing $e_n/n$ with $v_i(n)/n$ and applying \Cref{prop.CodeThresholds}.
Since there are only finitely many points, the comparisons hold simultaneously for all indices when $n \gg 0$.
\end{proof}

In particular, if $\lambda_i>a$, any slope $c$ such that $a<c<\lambda_i$ yields socle words somewhere in $Z$, but not at $P_i$. 
However, this does not exclude a one-block word of a different jet shape at $P_i$. 
The one-block-word threshold has its own asymptotic linear growth, determined by deleting one point. We present this in the following result.

\begin{lemma}
    \label{lem.muAsymp}
Let $a_1=\min_i\ahat(I_{Z\setminus\{P_i\}})$. Then $\displaystyle \lim_{n\to\infty}\frac{\mu(n)}n=a_1$.
Futhermore, if $a_1<a$, then for all $n\gg0$, we have
\[
 \mu(n)=\min_i\alpha(I_{Z\setminus\{P_i\}}^{(n)}).
\]
\end{lemma}

\begin{proof}
Write $b_n=\min_i\alpha(I_{Z\setminus\{P_i\}}^{(n)})$. Then
$b_n/n\to a_1$ and $b_n\le \mu(n)\le \vv(I^{(n)})$. 
%by the definition of $\mu(n)$ and \Cref{prop.CodeThresholds}.
If $a_1<a$, then $b_n<\alpha(I^{(n)})$ for $n\gg0$. 
Hence a nonzero form with degree $b_n$ cannot belong to $I^{(n)}$, thus, $\mu(n)=b_n$ and the limit follows. If $a_1=a$, the limit follows by squeezing between $b_n/n$ and $\vv(I^{(n)})/n$.
\end{proof}

In particular $\mu(n)$ and $\vv(I^{(n)})$ need not have the same growth rate. Note that $\mu(n)$ is the first degree for the loss of guaranteed detection of one-block error; not the threshold for the loss of guaranteed correction of one-block error, which already requires distance at least three.

\par
\vspace{0.3em}
We now consider degrees below the global asymptotic threshold. We shall see that the information rate follows from injectivity of the evaluation map and a dimension calculation, while the block distance is controlled by the Waldschmidt constants of subconfigurations. 
The following result separates the role of the subconfiguration constants from that of the $\vv$-number.

\begin{proposition}
    \label{prop.twosideddistance}
Let $0<c<a$ and let $e_n$ be nonnegative integers with $e_n/n\to c$. Set
\[
 t_-(c)=\max\{|T|:T\subseteq Z,\ \ahat(I_T)<c\},\qquad
 t_+(c)=\max\{|T|:T\subseteq Z,\ \ahat(I_T)\le  c\}.
\]
Then the evaluation map $\phi_{n,e_n}$ is eventually (that is, for $n\gg0$) injective, and
\[
 \lim_{n\to\infty}R(\C(Z,n,e_n))=\frac{c^N}{s},\qquad
 s-t_+(c)\le \dist_\blk(\C(Z,n,e_n))\le  s-t_-(c)
\]
for all $n\gg0$. In particular, the eventual distance is exactly determined when $c$ is not the Waldschmidt constant of a subconfiguration of $Z$.
\end{proposition}

\begin{proof}
For $n\gg0$, we have $e_n<\alpha(I^{(n)})$.
Hence, the evaluation map is injective for $n\gg0$, thus, the information rate limit follows from dimension count. If a nonzero word
vanishes on $T$, its representative is a nonzero element of
$(I_T^{(n)})_{e_n}$, so $e_n\ge  n\ahat(I_T)$. If $|T|>t_+(c)$, then $e_n\ge  n\ahat(I_T)>nc$.
Because there are finitely many such subsets, this contradicts $e_n/n\to c$. Such subsets therefore cannot be zero blocks of a nonzero word for large $n$, proving the lower bound.

For the upper bound, choose $T$ realizing $t_-(c)$. Then
$\alpha(I_T^{(n)})\le  e_n$ for $n\gg0$. Multiplying a nonzero form of minimum degree in $I_T^{(n)}$ by a nonzero form thus gives a form in $(I_T^{(n)})_{e_n}$. 
Since its degree is less than $\alpha(I^{(n)})$, it represents a nonzero word of weight at most $s-|T|$.
Lastly, if no subconfiguration has Waldschmidt constant $c$, then $s-t_-(c)=s-t_+(c)=\dist_\blk(\C(Z,n,e_n))$.
\end{proof}

\begin{corollary}
    \label{cor.Codes}
Fix $0<\epsilon<1$ and denote
\[
 e_n=\lfloor(1-\epsilon)\vv(I^{(n)})\rfloor,\qquad
 \C_{n,\epsilon}=\C(Z,n,e_n),\qquad
 t^*(\epsilon)=\max\{|T|:T\subseteq Z,\
 \ahat(I_T)\le (1-\epsilon)a\}.
\]
Then the evaluation map $\phi_{n,e_n}$ is eventually injective, in particular,
\[
 \lim_{n\to\infty}R(\C_{n,\epsilon})
 =(1-\epsilon)^N\frac{a^N}{s},\qquad
 \sup_{0<\epsilon<1}\lim_{n\to\infty}R(\C_{n,\epsilon})
 =\frac{a^N}{s}\le 1,
\]
and eventually
\[
 \dist_\blk(\C_{n,\epsilon})\ge  s-t^*(\epsilon),\qquad
 \liminf_{n\to\infty}\delta_\blk(\C_{n,\epsilon})
 \ge 1-\frac{t^*(\epsilon)}s.
\]
Set $\epsilon_0=1-a_1/a$. The block distance is eventually at least
$2$ if $\epsilon>\epsilon_0$, and eventually $1$ if
$0<\epsilon<\epsilon_0$. 
%At $\epsilon=\epsilon_0$, the slope information alone does not decide the eventual distance.
\end{corollary}

\begin{proof}
Since $Z$ is nonempty, $a\ge 1$. \Cref{thm.MainTheorem} gives
$e_n/n\to(1-\epsilon)a\in(0,a)$, so applying
\Cref{prop.twosideddistance} with $c=(1-\epsilon)a$ directly yields the two displayed equalities and bounds. Note that information rates are at most $1$, hence $a^N\le s$.
If $\epsilon>\epsilon_0$ then $c=(1-\epsilon)a<a_1$, hence, no subset of size $s-1$ has Waldschmidt constant at most $c$, therefore, the lower distance bound is at least $2$. 
If $c>a_1$, some subset of size $s-1$ has Waldschmidt constant strictly less than $c$, therefore, the upper distance bound is $1$.
For $s=1$, $a_1=0$, $\epsilon_0=1$, the distance is always $1$.
\end{proof}

We remark that the limiting information rates approach $1$ precisely when $a^N=s$. Also, replacing $e_n$ by $\lfloor(1-\epsilon)na\rfloor$ gives the same information rate and distance conclusions. 
The main contributions of \Cref{thm.MainTheorem} are the separator interpretation and the pointwise thresholds in
\Cref{prop.CodeThresholds,cor.LocalCodeAsymptotics}. 
The upper bound $a^N/s$ concerns this particular construction, not all degree choices as for fixed $n$, sufficiently large degrees give surjective evaluation and information rate $1$.
\par
\vspace{0.3em}
We now consider specific configurations of points including the following result for Cartesian grids that were originally used in the construction of multiplicity codes.

\begin{lemma}
    \label{lem.gridSZ}
Let $A\subseteq\kk$ have $k\ge 1$ elements and let $Z=A^N$ in the chart
$x_0\neq0$. For every nonempty subset $T\subseteq Z$ and $n\ge 1$, we have
\[
 \alpha(I_T^{(n)})\ge \frac{n|T|}{k^{N-1}},\qquad
 \ahat(I_T)\ge \frac{|T|}{k^{N-1}}.
\]
If $T$ is the union of $j$ parallel coordinate hyperplane slices, then the equality holds:
$|T|=jk^{N-1}$, $\alpha(I_T^{(n)})=nj$, and $\ahat(I_T)=j$.
In particular, $|Z|=s=k^N$ and $\ahat(I_Z)=k=s^{1/N}$.
\end{lemma}

\begin{proof}
Dehomogenize $0\neq F\in(I_T^{(n)})_e$ to a nonzero polynomial $f$ of degree at most $e$. The multiplicity Schwartz--Zippel bound \cite[Lemma 8]{DKSS13} gives
\[
 n|T|\le \sum_{P\in A^N}\operatorname{mult}(f,P)
 \le \deg(f)k^{N-1}\le  ek^{N-1}.
\]
Since this is true for any $0\neq F\in I_T^{(n)}$, the lower bound for the initial degrees and the Waldschmidt constant follow.
For slices with first coordinate in $A'\subseteq A$, $|A'|=j$, the form
$\prod_{b\in A'}(x_1-bx_0)^n$ vanishes on $T$ and has degree $nj$, attaining the lower bound.
\end{proof}

\begin{example}
    \label{ex.grid}
For $Z=A^N$, with notations as in \Cref{cor.Codes} we have $\displaystyle \lim_{n\to\infty}R(\C_{n,\epsilon})=(1-\epsilon)^N$. Moreover, \Cref{lem.gridSZ} gives
\[
 \dist_\blk(\C_{n,\epsilon})\ge \lceil\epsilon s\rceil
 \quad(n\gg0),\qquad
 \liminf_{n\to\infty}\delta_\blk(\C_{n,\epsilon})\ge \epsilon >0.
\]
Indeed, $\ahat(I_T)\le (1-\epsilon)k$ implies
$|T|\le (1-\epsilon)s$, hence, $t^*(\epsilon)\leq\lfloor(1-\epsilon)s\rfloor$ proving the two inequalities.

We remark that when the block length is fixed, positive relative block distance does not necessarily guarantee correction of a block error.
In fact, the well-known Singleton bound gives $ R(C)\le \dfrac{s-\dist_\blk(C)+1}{s}$.
Consequently, if $(1-\epsilon)^N>1-1/s$, then eventually $R(\C_{n,\epsilon})>1-1/s$, which forces block distance one. Its relative value is still $1/s$, but no block error can be corrected.
\end{example}

\begin{example}
    \label{ex.LocalCodeSlopes}
Consider the configuration of seven point as in \Cref{ex.localVNum}, defined over $\kk$ with $q\ge 3$. 
The B\'ezout arguments in that example apply over $\kk$ and give $\alpha(I^{(n)})=2n$ and $\vv_Q(I^{(n)})\ge \frac{5n+1}{2}$.
In fact, the slopes of local $\vv$-numbers are given by
\[
 \lambda_{P_i}=2\quad(1\le  i\le 6),\qquad
 \lambda_Q=\frac52.
\]
To prove this, let $M_j$ be the line joining $P_j$ and $P_{j+3}$ for
$j=1,2,3$ and use the same symbols for their linear equations. 
No such lines passes through $Q$. For $n=2r+1$, the form $L_1^rL_2^r(M_1M_2M_3)^{r+1}$ has degree $5r+3$, vanishes to order exactly $n-1$ at $Q$, and order at least $n$ at the other six points. 
The lower bound and the existence of the limit of the local $\vv$-numbers therefore give $\lambda_Q=5/2$. 
At $P_1$, the form $L_1^{n-1}L_2^nM_2M_3$ is a separator of degree $2n+1$. 
Together with \Cref{cor.vNum&alpha}, this gives
$2n-1\le \vv_{\pp_1}(I^{(n)})\le 2n+1$. Thus $\lambda_{P_1}=2$ and similar argument gives $\lambda_{P_i}=2\quad(2\le  i\le 6)$. 

Using notation as in \Cref{cor.LocalCodeAsymptotics}, for any $2<c<5/2$, socle words eventually exist at each of the six points $P_i$'s, but not at $Q$. For $c>5/2$, they eventually exist at every point. This illustrates the additional information provided by our local asymptotic result beyond the global slope $a=2$.
\end{example}

We conclude the section with a discussion on possible extensions of our results to more general constructions of multiplicity codes. First, we consider the construction on a fat point scheme. 
Let $I=\bigcap_i^s\pp_i^{m_i}$ with $m_i\ge 1$. 
The jet evaluation map evaluates local representatives to order up to $nm_i-1$ at $P_i$. Denote the resulting code by $\C_{\mathbf m}(Z,n,e)$, then its kernel is $(I^{(n)})_e$, and its blocks have dimensions $B_{i,n}=\binom{nm_i+N-1}{N}$. 
Because the block sizes may differ, a natural information rate is given by
$R(\C_{\mathbf m}(Z,n,e))=\dfrac{\dim_\kk \C_{\mathbf m}(Z,n,e)}{\sum_{i=1}^sB_{i,n}}$. 
We have the following result, whose proof makes use of \Cref{cor.VNumFat}, \Cref{thm.localVNum}, and the colon criterion in the proof of \Cref{prop.CodeThresholds}; and the argument is similar to that of the corresponding result for reduced points. 
We leave the proof to the interested reader.

\begin{proposition}
    \label{prop.FatCodes}
Write $a=\ahat(I)$ and fix $0<\epsilon<1$. For
$e_n=\lfloor(1-\epsilon)\vv(I^{(n)})\rfloor$, the evaluation map is eventually
injective and
\[
 \lim_{n\to\infty}R(\C_{\mathbf m}(Z,n,e_n))
 =\frac{(1-\epsilon)^Na^N}{\sum_i^s m_i^N},\qquad
 a^N\le \sum_i^s m_i^N.
\]
For every $e\geq\vv(I^{(n)})$, there is a one-block word supported at some
$P_i$ whose only possibly nonzero derivatives have order $nm_i-1$. Consequently,
\[
 \delta_{\mathrm{flat}}(\C_{\mathbf m}(Z,n,e))
 \le \frac{\max_i\binom{nm_i+N-2}{N-1}}{\sum_{i=1}^sB_{i,n}}=O(n^{-1}).
\]
Furthermore, the statement of \Cref{cor.LocalCodeAsymptotics}
also holds for these fat-point codes with highest derivative order $nm_i-1$ at $P_i$.
\end{proposition}

\begin{comment}
\begin{proof}
By \Cref{cor.VNumFat}, $e_n/n\to(1-\epsilon)a<a$, thus, the evaluation map is eventual
injectivity as $\alpha(I^{(n)})\geq na$. In particular,
\[
 R_\kk(\C_{\mathbf m}(Z,n,e_n))=\frac{\binom{e_n+N}{N}}{\sum_i\binom{nm_i+N-1}{N}}
\]
Taking leading terms proves the information rate limit formula.
Letting $\epsilon\to0^+$ and using the fact that information rate is at most $1$ gives the stated inequality.
The colon criterion in the proof of \Cref{prop.CodeThresholds} now requires orders at least $nm_j$ for $j\neq i$ and exactly $nm_i-1$ at $i$. Its top layer has
dimension $\binom{nm_i+N-2}{N-1}$. The same argument proves the exact
thresholds as in the statement of \Cref{cor.LocalCodeAsymptotics} and the flattened bound, while \Cref{thm.localVNum} gives the pointwise asymptotic statements.
\end{proof}
\end{comment}
We finish with a brief connection to general multiplicity codes, where one prescribes a finite decreasing set of derivatives rather than all orders below a fixed integer; see \cite{MFLMRS25}.
At each point $P$, choose homogeneous linear coordinates with
$z_0(P)\neq0$ and $\pp_P=(z_1,\ldots,z_N)$, and independently choose a
finite nonempty decreasing set $\mathcal J_P\subseteq\NN^N$. 
Here decreasing means that $\boldsymbol\alpha\in\mathcal J_P$ and
$0\leq\boldsymbol\beta\leq\boldsymbol\alpha$ coordinatewise imply
$\boldsymbol\beta\in\mathcal J_P$. Let
\[
 Q_P=(\underline{z}^{\boldsymbol\beta}:=z_1^{\beta_1}\cdots z_N^{\beta_N}:\boldsymbol\beta=(\beta_1,\ldots ,\beta_N)\notin\mathcal J_P).
\]
One can check that
\[
 F\in(Q_P)_e\quad\Longleftrightarrow\quad
 D^{(\boldsymbol\alpha)}(F/z_0^e)(P)=0
 \quad\text{for every }\boldsymbol\alpha\in\mathcal J_P.
\]
The ideal $Q_P$ is $\pp_P$-primary as it is the extension of an ideal primary to $(z_1,\ldots,z_N)$ in $\kk[z_1,\ldots,z_N]$. 
Thus $J=\bigcap_{P\in Z}Q_P$ is unmixed, and the joint degree-$e$ evaluation map $\psi_{n,e}$ has kernel $J_e$. 
All $Q_P$'s are ideals of $S$, although the linear coordinates used to define them may differ from point to point. 
General decreasing derivative sets depend on these choices of local parameters. 
Nevertheless, each point may use its own affine chart and a single chart containing all evaluation points is not required.

A natural asymptotic construction fixes these ideals and uses
\[
 \mathcal J_{P,n}=\{\boldsymbol\alpha:\underline{z}^{\boldsymbol\alpha}\notin Q_P^n\}.
\]
These are finite decreasing sets. If $E_P=\NN^N\setminus\mathcal J_P$, then $\mathcal J_{P,n}=\NN^N\setminus(E_P+\cdots+E_P)$, with $n$ summands $E_P$.
For example, $Q_P=(z_1^2,z_2^3)$ gives
\[
 \mathcal J_{P,n}
 =\{(a,b):\lfloor a/2\rfloor+\lfloor b/3\rfloor<n\}.
\]
In coding terms, the block at $P$ records exactly these derivatives and has $|\mathcal J_{P,n}|$ scalar coordinates. Since every $Q_P^n$ remains $\pp_P$-primary, in every characteristic we have
\[
 J_n=\bigcap_PQ_P^n=J^{(n)},\qquad
 \ker\psi_{n,e}=(J^{(n)})_e.
\]
Consequently, our asymptotic results apply.

More generally, one may prescribe finite nonempty decreasing sets
$\mathcal J_{P,n}$ satisfying the following graded condition
\[
 E_{P,n}+E_{P,m}\subseteq E_{P,n+m},
 \text{ where } E_{P,n}=\NN^N\setminus\mathcal J_{P,n}.
\]
Equivalently, the ideals $Q_{P,n}=(\underline{z}^{\boldsymbol\alpha}:
\boldsymbol\alpha\in E_{P,n})$ satisfy $Q_{P,n}Q_{P,m}\subseteq Q_{P,n+m}$. 
With $Q_{P,0}=S$, they therefore form a \emph{graded families}, and so do their intersections $J_n=\bigcap_PQ_{P,n}$.
If the derivative sets are also increasing with $n$, the ideal family is also a \emph{filtration}. 
It would be interesting to determine conditions under which their $\vv$-numbers have the same asymptotic growth as their initial degrees, and to translate such results into coding results for the associated codes.

\subsection*{AI Statement} The core mathematical results of this manuscript were originally developed and written before the AI era, and the early version sent to experts did not use any AI assistance. 

During the preparation of this revised manuscript, the author used OpenAI’s ChatGPT 6 Astra for proofreading. It found and corrected a minor gap in the proof of \Cref{prop.StrictIncreaseIntersectionPowerPrimes} and one in the proof of \Cref{prop.VeryGenFat}. The other contents of Sections 2-6 remain unchanged. Section 7 was substantially rewritten incorporating many helpful suggestions from experts with the assistance of ChatGPT 6 Astra for better exposition, especially with the highlight on the two different metrics and the expository using local representatives of the homogeneous polynomials when defining the jet-evaluation map. The author assumes responsibility for the mathematical content and the final manuscript.

\newcommand{\etalchar}[1]{$^{#1}$}

\end{document}